\documentclass[11pt,letterpaper]{amsart}

\usepackage{amssymb}
\usepackage{lmodern}
\usepackage{mathtools}
\usepackage{hyperref}
\usepackage{mathrsfs}
\mathtoolsset{showonlyrefs}
\usepackage{indentfirst} 

\hypersetup{colorlinks=true,urlcolor=black,  pdftitle={Affine Fractional Lieb-Thirring Inequalities},
    pdfauthor={Dylan Langharst}}

\newtheorem{conj}{Conjecture}
\newtheorem{thm}[conj]{Theorem}
\newtheorem{lem}[conj]{Lemma}
\newtheorem{prop}[conj]{Proposition}
\newtheorem{cor}[conj]{Corollary}

\newcommand{\vol}{\mathrm{Vol}}

\newcommand{\N}{\mathbb{N}}
\newcommand{\C}{\mathbb{C}}

\def\s{\mathbb{S}}

\def\R{{\mathbb R}}
\def\B{B_2^n}
\def\phi{\varphi}

\def \Tr{\operatorname{Tr}}

\begin{document}

\title[Affine Fractional Lieb-Thirring]{Affine Fractional Lieb-Thirring Inequalities}

\author{Dylan Langharst}
\address{Department of Mathematical Sciences \\
Carnegie Mellon University \\
Wean Hall, Pittsburgh, PA 15213, USA}
\email{dlanghar@andrew.cmu.edu}


\begin{abstract}
The Lieb--Thirring inequalities from mathematical physics bound moments of the negative eigenvalues of Schr\"odinger operators and admit equivalent kinetic formulations for orthonormal systems. Using tools from convex geometry, we establish an affine invariant kinetic $L^p$ Lieb--Thirring inequality for $p\geq 1$, with the same optimal constant as the classical inequality. We also prove an affine $s$th fractional $L^p$ Lieb--Thirring inequality for $0<s<1$ and $p\geq 1$, with an explicit positive constant depending only on the dimension, $s$, and $p$. The optimal affine and classical kinetic constants are asymptotically equivalent as $n\to\infty$ or $s\to0^+$.
 \end{abstract}

\maketitle

\section{Introduction}
We denote by $\R^n$ the $n$-dimensional Euclidean space with its usual structure and by $\B\subset \R^n$ the unit Euclidean ball. Its volume is $\omega_n=\frac{\pi^\frac{n}{2}}{\Gamma(1+\frac{n}{2})}$. We always assume that $n\geq 2$, unless otherwise stated. We use the usual inner-product on $L^2(\R^n)$, for $u,w:\R^n\to\C$,
\[
\langle u,w\rangle = \int_{\R^n}\overline{u(x)}w(x)dx.
\]
We set $\R_+=[0,\infty)$ and write $t_{\pm}=\max\{0,\pm t\}$.

A theme in affine geometry over the past few decades has been the establishment of affine-invariant analogues of classical inequalities from analysis. These extensions are usually stronger. One has to look no further than the sharp $L^p$ Sobolev inequality. Recall that this inequality states, for $p\in [1,n)$,
\begin{equation}
	\label{eq:lp_sobolev}
a_{n,p}\|f\|_{L^{\frac{np}{n-p}}}\leq \|\nabla f\|_{L^p}, \qquad f\in W^{1,p}(\R^n),
\end{equation}
where $a_{n,p}$ is the Aubin-Talenti constant. In this sharp form, it can be found in Federer and Fleming \cite{FF60}, Fleming and
Rishel \cite{FR60}, Maz'ya \cite{VGM60} for $p=1$, and Aubin \cite{Aubin1} and Talenti \cite{Talenti1} for $p\in (1,n)$. Here, we used the norms
\[
\|f\|_{L^\alpha}=\left(\int_{\R^n}|f(x)|^\alpha dx\right)^\frac{1}{\alpha}, \qquad \|f\|_{L^\infty}=\operatorname{ess}\sup |f|.
\]

The affine $L^p$ Sobolev inequality is precisely
\begin{equation}\label{eq 8.25.5}
	a_{n,p} \|f\|_{L^{\frac{np}{n-p}}}\leq \mathcal{E}_p(f),
\end{equation}
where $\mathcal{E}_p(f)$ is the \textit{$p$th affine-energy} of $f\in W^{1,p}(\R^n)$, whose exact formula is not necessary for our investigations. Writing $\operatorname{SL}(n)$ for the set of volume preserving linear transformations on $\R^n$, the affine energy satisfies 
$$\mathcal{E}_p(f)=\mathcal{E}_p(f\circ \phi), \qquad \phi\in \operatorname{SL}(n)$$
and $\mathcal{E}_p(f)\leq \|\nabla f\|_{L^p}$, with equality for radial functions. The inequality \eqref{eq 8.25.5} was established by G. Zhang \cite{GZ99} when $p=1$ and $f\in C^1_c(\R^n)$; therefore, by density it extends to $W^{1,1}(\R^n)$. T. Wang later completed the $p=1$ case, establishing \eqref{eq 8.25.5} on its natural domain $\operatorname{BV}(\R^n)$, the functions of bounded variation \cite{TW12}. In the intermediate years, E. Lutwak, D. Yang and G. Zhang \cite{LYZ02} established \eqref{eq 8.25.5} for $p\in (1,n)$ on $W^{1,p}(\R^n)$, with equality characterization. The engine powering these results is the $L^p$ Brunn-Minkowski theory from convex geometry established in the works \cite{LE93,LE96,LZ97}; in particular, the $L^p$ Petty's projection inequality \cite{LYZ00}. An asymmetric (and even stronger) version of \eqref{eq 8.25.5} is due to Haberl and Schuster \cite{HS2009, HS09}. This was extended even further to the setting of block spaces in \cite{HLPRY25,HLPRY25_2}.

Several other affine-invariant extensions of inequalities from analysis include the Lorentz-Sobolev inequality \cite{LXZ11,LZ24}, the Faber-Krahn inequality \cite{HJM21}, the Moser-Trudinger inequality \cite{CLYZ09,HSX12,LRZ24}, the Gagliardo-Nirenberg inequality \cite{HSX12,ZZ11,LRZ24}, the {P}\'olya-{S}zeg\"o rearrangement inequality \cite{LYZ02,CLYZ09,HSX12,NVH16,LRZ24} and logarithmic-Sobolev inequalities \cite{CX26} (among others). Particularly relevant to our studies herein are the affine Hardy-Littlewood-Sobolev \cite{HL26} and fractional Sobolev inequalities \cite{HL24,HL25} by J. Haddad and M. Ludwig.

In this work, we add to this family of affine-invariant inequalities. A seminal result in mathematical physics and analysis is the $L^p$ \textit{Lieb--Thirring inequality}. Fix $p\geq 1$. Let $V:\R^n\to\R$ be measurable, with $V_-\in L^{p+\frac n2}(\R^n)$ and $V_+\in L^1_{\mathrm{loc}}(\R^n).$ We denote by $-\Delta+V$ the self-adjoint \textit{Schr\"odinger operator} on $L^2(\R^n)$ which acts via the quadratic form $$\langle u,(-\Delta+V)u\rangle=\int_{\R^n}|\nabla u(x)|^2\,dx+\int_{\R^n}V(x)|u(x)|^2\,dx.$$ Lieb and Thirring proved \cite{LT75,LT76} that there exists an optimal constant $0<L_{p,n}<\infty$, depending only on $n$ and $p$, for which
\begin{equation}
    \sum_j|\lambda_j|^p=:\Tr\bigl(-\Delta+V\bigr)^p_-
    \leq
    L_{p,n}\int_{\R^n}V_-(x)^{p+\frac n2}\,dx,
    \label{eq:LT}
\end{equation}
where $\{\lambda_j\}$ denotes the negative eigenvalues of $-\Delta+V$ and the sum may be finite or infinite. The famous Aizenman-Lieb moment-lifting argument shows that the existence of $L_{p,n}$ when $p>1$ follows from the existence of $L_{1,n}$ \cite{AL78}. Importantly, the lifting argument does not, in general, preserve the optimal constant. In fact, the precise value of $L_{p,n}$ is not known in general. Lieb and Thirring \cite{LT76} conjectured it to be
\[
\max\left\{L_{p,n}^{\mathrm{cl}},L_{p,n}^{\mathrm{K}}\right\}.
\]
This conjecture was shown to be false in \cite{FGL21}. We note that this counterexample excluded arguably the most important case, $p=1$; this case remains unresolved, 50 years later. In turn,
$$L^{\mathrm{cl}}_{p,n}=\frac{\omega_n}{(2\pi)^n}\frac{\Gamma(\frac{n}{2}+1)\Gamma(p+1)}{\Gamma(p+\frac{n}{2}+1)}$$
is the sharp constant in \textit{Weyl's law} \cite[Theorem 12.12]{LL01} (see also \cite{FGL21}), which states  that
\begin{align*}
\Tr\left(-h^2 \Delta+V\right)_{-}^p &\approx_{h\to 0^+} \frac{1}{(2 \pi)^n} \int_{\R^n}\int_{\R^n}\left(|h y|^2+V(x)\right)_{-}^p d y dx 
\\
&=L_{p, n}^{\mathrm{cl}} h^{-n} \int_{\R^n} V(x)_{-}^{p+\frac{n}{2}} d x
\end{align*}
(the so-called semi-classical limit), and $L^{K}_{p,n}$ is the constant in the Poincar\'e-type inequality (see J. Keller's work \cite{KJ61}),
\[
|\lambda_1(-\Delta+V)|^p
\le
L_{p,n}^{\mathrm K}
\int_{\mathbb R^n}V_-(x)^{p+\frac{n}{2}}\,dx,
\]
where $\lambda_1$ is the largest, in absolute value, negative eigenvalue of $-\Delta+V$.

Literature concerning its computation is extensive. We mention just a few of the important results. In 2000, A. Laptev and T. Weidl \cite{LW00} showed that $L_{p,n}=L^{\mathrm{cl}}_{p,n}$ for the range $p\ge\frac32$ and $n\ge1$. The rise of artificial intelligence has led to a series of spectacular results. In a preprint from September 2026 \cite{RS26}, L. Read and M. Schulz produced the explicit value of $L_{1,1}=\frac{4}{3\sqrt{3}\pi}$. That same month, an OpenAI preprint \cite{OpenAI26} states the formula $L_{p,1}=2\left(\frac{p-\frac12}{p+\frac12}\right)^{p-\frac12}L^{\mathrm{cl}}_{p,1}$ for $\frac12<p<\frac32$. 

The physical significance of \eqref{eq:LT} is particularly transparent in its equivalent kinetic formulation, which is pertinent to our investigations. Let $\boldsymbol{u}=\{u_j\}\subset H^1(\R^n)$ be an orthonormal system of complex-valued functions in $L^2(\R^n)$ (the so-called \textit{orbitals}). Let a sequence $\boldsymbol{n}=(n_j)_j$ satisfy $0 < n_j\leq1$ and $\sum_j n_j<\infty$. Define the one-particle density matrix $\gamma$ in braket notation by $\gamma=\sum_{j}n_j|u_j\rangle \langle u_j|$. Its action on $L^2(\R^n)$ is
\begin{equation}
\label{eq:density_matrix}
(\gamma f)(x)
=
\sum_j n_j u_j(x)
\int_{\R^n}\overline{u_j(y)}f(y)\,dy.
\end{equation}
Define the particle density function
\begin{equation}
\label{eq:density_function}
\rho(x)=\sum_j n_j|u_j(x)|^2.
\end{equation}
Then, $0\leq\gamma\leq I$, and $\Tr\gamma=\int_{\R^n}\rho(x)\,dx=\sum_j n_j.$ Its kinetic energy is
\[
\Tr(-\Delta\gamma)
:=
\sum_j n_j\int_{\R^n}|\nabla u_j(x)|^2\,dx.
\]
The number of orbitals $u_j$ matches the number of weights $n_j$; we call this the \textit{rank} of the system $(\boldsymbol n,\boldsymbol{u})$, which equals the rank of $\gamma$. We say the system has \textit{finite rank} if there are $N$ orbitals $u_j$ for some $N\in \N$.

We introduce the norms for $p\geq 1$ and a sequence $\boldsymbol n=(n_j)_j$
\[
\|\boldsymbol n\|_{\ell^p}=\left(\sum_{j=1}^\infty |n_j|^p\right)^\frac{1}{p}, \qquad \|\boldsymbol n\|_{\ell^\infty}=\sup|n_j|.
\]
We denote by $p^\prime=\frac{p}{p-1}$ the H\"older conjugate of $p$; if $p=1$, then $p^\prime=\infty$. The kinetic formulation of the Lieb--Thirring inequality is precisely that
\begin{equation}
    \Tr\bigl((-\Delta)\gamma\bigr)\, \|\boldsymbol n\|_{\ell^{p^\prime}}^\frac{2p}{n} \geq 
K_{p,n}\|\rho\|_{L^{\alpha^\prime}}^{1+\frac{2p}{n}},
    \label{eq:LT-kinetic}
\end{equation}
where $\alpha=p+\frac{n}{2}$. The inequalities \eqref{eq:LT} and \eqref{eq:LT-kinetic} are equivalent, and their optimal constants satisfy
\[
K_{p,n}\,L_{p,n}^\frac{2}{n}
=
\frac{n}{n+2p}
\left(\frac{2p}{n+2p}\right)^\frac{2p}{n}.
\]

We briefly mention how to physically interpret this result, when $p=1$. For a system of $M$ spinless fermions, which is mathematically forced by the constraint $\sum_j n_j=M$, the Pauli exclusion principle, encoded by $0<n_j\leq1$, limits the occupation of each orbital $u_j$ and requires at least $M$ occupied orbitals. The function $\rho$ represents the particle number density, while $\Tr(-\Delta\gamma)$ is the total kinetic energy of the system in natural units. In particular, if $\rho$ is supported in a measurable set $\Omega\subset \R^n$ of finite volume, H\"older's inequality and \eqref{eq:LT-kinetic} imply
\[
\frac{\Tr(-\Delta\gamma)}{M}
\geq
K_{1,n}\left(\frac{M}{\vol_n(\Omega)}\right)^\frac{2}{n},
\]
where $\vol_n(\cdot)$ denotes the Lebesgue measure on $\R^n$; the above inequality quantifies the increasing kinetic cost of concentrating fermions in $\Omega$.

We now set the stage for our new results, which utilize the kinetic formulation \eqref{eq:LT-kinetic}. With the same weights $\boldsymbol n =(n_j)_j$ and orthonormal system $\boldsymbol{u}=\{u_j\}$, define the first affine particle density function
\begin{equation}
\label{eq:affine_rho_first}
\rho_1(\theta)=\sum_{j}n_j\int_{\R^n}|\langle \theta,\xi \rangle|^{2} |\hat{u_j}(\xi)|^2 d\xi, \qquad \theta\in \s^{n-1},
\end{equation}
where $\hat{\cdot}$ is the Fourier transform operation (see Section~\ref{sec:prelim}).
 
Next, we let $\sigma_n$ denote the Haar probability measure on $\s^{n-1}$ and define the constant
\[
m_{n,p}=\int_{\s^{n-1}}|\theta_1|^{p}d\sigma_n(\theta) = \frac{\Gamma\!\left(\frac{n}{2}\right)\Gamma\left(\frac{p+1}{2}\right)}{\sqrt{\pi}\,\Gamma\left(\frac{n+p}{2}\right)}, \quad p>-1,
\]
and define the \textit{first affine Lieb-Thirring energy} as
\begin{equation}
\label{eq:affine_energy_first}
\mathcal E_1^{\mathrm{aff}}(\boldsymbol n,\boldsymbol u)
=
\frac1{m_{n,2}}
\left(
\int_{\s^{n-1}}
\rho_1(\theta)^{-\frac{n}{2}}\,d\sigma_n(\theta)
\right)^{-\frac{2}{n}}.
\end{equation}
We will show that this simplifies to the pleasant expression
\begin{equation}
\label{eq:simple}
\mathcal E_1^{\mathrm{aff}}(\boldsymbol n,\boldsymbol u)
=
\inf_{A\in \operatorname{SL}(n)}
\sum_jn_j\|\nabla(u_j\circ A)\|_{L^2}^2,
\end{equation}
where $\boldsymbol{u}\circ A=\{u\circ A:u\in \boldsymbol{u}\}$. Our first result is the following.
\begin{thm}[Affine $L^p$ kinetic Lieb-Thirring inequality]
\label{t:LT1}
    Let $\boldsymbol u=\{u_j\}_j\subset H^1(\R^n)$ be orthonormal in $L^2(\R^n)$, and let $\boldsymbol n=(n_j)_j\subset (0,1]$. Let $p\geq 1$ and set $\alpha=p+\frac{n}{2}$. Then, 
    \[
\mathcal E_1^{\mathrm{aff}}(\boldsymbol n,\boldsymbol u)\,
\|\boldsymbol n\|_{\ell^{p^\prime}}^\frac{2p}{n}
\;\ge\;
K_{p,n}\,
\|\rho\|_{L^{\alpha^\prime}}^{1+\frac{2p}{n}},
\]
and the constant is sharp.
\end{thm}

Over the past half century, generalizations of the $L^p$ Lieb-Thirring inequality to the fractional Laplacian $(-\Delta)^s$ for $0<s<1$ have been established. The following $s$th Fractional $L^p$ Lieb-Thirring inequality was first established by I. Daubechies \cite{DI83}, see also \cite[Theorem 5.4.2]{FR18}. 

\medskip

\noindent {\bf The Fractional $L^p$ Lieb-Thirring inequality.} Let $0<s\leq 1$ and $p\geq 1$. Then, there exists an optimal constant $0<L_{p,n,s}<\infty$ such that, for every measurable $V:\R^n\to\R$ with $V_+\in L^1_{\operatorname{loc}}(\R^n)$ and $V_-\in L^{p+\frac{n}{2s}}(\R^n)$, one has
\begin{equation}
\label{eq:SPLT}
\sum_j|\lambda_j|^p =:\Tr((-\Delta)^s+V)_-^p\leq L_{p,n,s} \int_{\R^n}V_-(x)^{p+\frac{n}{2s}}dx,
\end{equation}
where $\{\lambda_j\}$ denotes the negative eigenvalues of $(-\Delta)^s+V$. 

Of course, $L_{p,n}=L_{p,n,1}$. Like in the $s=1$ case, the value of the constant $L_{p,n,s}$ is not known in general. More often than not, progress is made in the form of bounds on $L_{p,n,s}$; see, e.g., \cite{FHJN21}, which also considers $s>0$. In this work, we use the conventional range $s\in (0,1]$.

The kinetic formulation of \eqref{eq:SPLT} is precisely, for $p\geq 1, s\in (0,1]$ and $\alpha=p+\frac{n}{2s}$, the inequality
\begin{equation}
\label{eq:kinetic_SPLT}
\Tr\bigl((-\Delta)^s\gamma\bigr)\, \|\boldsymbol n\|_{\ell^{p^\prime}}^\frac{2sp}{n} \geq 
K_{p,n,s}\|\rho\|_{L^{\alpha^\prime}}^{1+\frac{2sp}{n}}
\end{equation}
where \eqref{eq:SPLT} and \eqref{eq:kinetic_SPLT} are equivalent and their optimal constants satisfy
\begin{equation}
\label{eq:constant_relate}
K_{p,n,s}\,
L_{p,n,s}^\frac{2s}{n}
=
\frac{n}{n+2sp}
\left(\frac{2sp}{n+2sp}\right)^\frac{2sp}{n}.
\end{equation}
Again, $K_{p,n}=K_{p,n,1}$. The matrix $\gamma$ and the function $\rho$ are still described by the setup \eqref{eq:density_matrix} and \eqref{eq:density_function}, respectively. The kinetic energy is $$\Tr\bigl((-\Delta)^s\gamma\bigr)=\sum_jn_j\langle u_j,(-\Delta)^su_j\rangle.$$ In turn, $\langle u,(-\Delta)^su\rangle$, which is a quadratic form and not necessarily a genuine inner-product, wears a few different hats; see Section~\ref{sec:prelim}. We were not able to find the equivalence in this stated generality (it is surely well-known). For completeness and ease of reference, Appendix~\ref{sec:SK} provides a self-contained proof of the equivalence. The argument follows the $s=1, p\geq 1$ case in \cite{FGL21} and the $0<s<1,p=1$ case in \cite[(9)--(11)]{FHJN21}.

Our affine Lieb-Thirring inequalities are represented using the kinetic formulation \eqref{eq:kinetic_SPLT}. With the same weights $\boldsymbol n =(n_j)_j$ and orthonormal system $\boldsymbol{u}=\{u_j\}$, define for $0<s<1$ the $s$th-affine particle density function
\begin{equation}
\label{eq:affine_rho}
\rho_s(\theta)=\sum_{j}n_j\int_{\R^n}|\langle \theta,\xi \rangle|^{2s} |\hat{u_j}(\xi)|^2 d\xi, \qquad \theta\in \s^{n-1}.
\end{equation}
We realize $\rho_s$ as a (potentially infinite) $L^{-2s}$ radial sum of fractional $L^2$ polar projection bodies. 

The corresponding replacement of the trace is an affine quantity. We define the \textit{$s$th-affine Lieb-Thirring energy} as
\begin{equation}
\label{eq:affine_energy}
\mathcal E_s^{\mathrm{aff}}(\boldsymbol n,\boldsymbol u)
=
\frac1{m_{n,2s}}
\left(
\int_{\s^{n-1}}
\rho_s(\theta)^{-\frac{n}{2s}}\,d\sigma_n(\theta)
\right)^{-\frac{2s}{n}}.
\end{equation}
This energy quantitatively improves upon the use of the trace. We show in Proposition~\ref{p:affine_inequality} that
\begin{equation}
\label{eq:affine_trace_relate}
\mathcal E_s^{\mathrm{aff}}(\boldsymbol n,\boldsymbol u) \leq \Tr((-\Delta)^s\gamma),\qquad 0 <s \leq 1,
\end{equation}
with equality when each orbital $u_j$ is radial. To elaborate upon the relation between $\mathcal{E}_s^{\operatorname{aff}}$ and affine-invariance, we establish in Proposition~\ref{p:affine_invariance} that, for every $0<s\leq 1$,
\[
\mathcal{E}_s^{\operatorname{aff}}(\boldsymbol n,\boldsymbol u)=\mathcal{E}_s^{\operatorname{aff}}(\boldsymbol n,\boldsymbol u\circ \varphi), \qquad \phi\in \operatorname{SL}(n).
\]

Our main theorem in the fractional setting is as follows.
\begin{thm}[Affine fractional $L^p$ kinetic Lieb-Thirring inequality]
\label{t:LT}
    Let $0<s<1$ and let $p\geq 1$. Set $\alpha=p+\frac{n}{2s}$. Let $\boldsymbol u=\{u_j\}_j\subset H^s(\R^n)$ be orthonormal in $L^2(\R^n)$, and let $\boldsymbol n=(n_j)_j\subset (0,1]$. Then, there exists a sharp constant $0<K^{\operatorname{aff}}_{p,n,s}<\infty$ such that 
    \[
\mathcal E_s^{\mathrm{aff}}(\boldsymbol n,\boldsymbol u)\,
\|\boldsymbol n\|_{\ell^{p^\prime}}^\frac{2sp}{n}
\;\ge\;
K_{p,n,s}^{\mathrm{aff}}\,
\|\rho\|_{L^{\alpha^\prime}}^{1+\frac{2sp}{n}}.
\]
\end{thm}
By \eqref{eq:affine_trace_relate}, we have the relation $K_{p,n,s}\geq K_{p,n,s}^{\mathrm{aff}}$. We show at the end of Section~\ref{sec:main} that they asymptotically agree as $n\to \infty$. Our proof strategy for Theorem~\ref{t:LT} utilizes the $L^q$ Blaschke--Santal\'o inequality with $q=2s$ from convex geometry together with Aizenman--Lieb moment lifting. Formally, we prove Theorem~\ref{t:LT} with a potentially worse constant; the existence of a constant independent of the system $(\boldsymbol{n},\boldsymbol{u})$ then proves the existence of an optimal one. Most arguments in the theory of Lieb-Thirring inequalities are in the same spirit. In Theorem~\ref{t:one}, we establish the equality conditions when there is a single orbital $u$ and $p>0$.

We have a geometric interpretation of our main theorem. We define in \eqref{eq:fractional_body_system} below the star-shaped set $\Pi^{\ast,s}_2(\boldsymbol n,\boldsymbol u)$, which we call the fractional $L^2$ polar projection body associated with the system $(\boldsymbol n,\boldsymbol u)$.
\begin{cor}
\label{c:geo_inequality}
    Let $0<s<1$ and let $p\geq 1$. Let $\boldsymbol u=\{u_j\}_j\subset H^s(\R^n)$ be orthonormal in $L^2(\R^n)$. Let $\boldsymbol n=(n_j)_j\subset (0,1]$. Then, for $\alpha=p+\frac{n}{2s}$,
    \[
    \|\rho\|_{L^{\alpha^\prime}}^\frac{n}{2s}\vol_n(\Pi^{\ast,s}_2(\boldsymbol  n,\boldsymbol u))
\le\omega_n\left(\frac{n\omega_nb_{n,s}}{K_{p,n,s}^{\mathrm{aff}}}\right)^\frac{n}{2s}\left(\frac{\|\boldsymbol n\|_{\ell^{p^\prime}}}{\|\rho\|_{L^{\alpha^\prime}}}\right)^p,
    \]
    where $b_{n,s}$ is given by \eqref{eq:b_def}.
\end{cor}

To establish Theorem~\ref{t:LT}, we introduce for $0<s<1$ and $K\subset\R^n$ an origin-symmetric star body with the normalization $\vol_n(K)=\omega_n$, an anisotropic analogue of the fractional Laplacian via its action on $L^2$ as a quadratic form \eqref{eq:gamma_def_2}:
\[
\langle u,\Gamma_K^su\rangle =\frac{n+2s}{n\,m_{n,2s}\,\omega_n}
\int_K
\int_{\mathbb R^n}
|\langle z,\xi\rangle|^{2s}
|\widehat u(\xi)|^2\,d\xi\,dz.
\]
In Theorem~\ref{t:aniso} and Theorem~\ref{t:aniso_lift}, we establish anisotropic Lieb-Thirring inequalities for this operator when $p\geq 1$ (and we also establish the $p=0$ counting bound and the $0<p<1$ regime in Proposition~\ref{p:counting_lieb} and Theorem~\ref{t:ansito_LT}). Using the equivalence phenomenon in Appendix~\ref{sec:SK}, we deduce an equivalent kinetic formulation for $p\geq 1$ in Corollary~\ref{cor:kinetic_iso_LT}. Finally, since
\begin{equation*}
\mathcal E_s^{\mathrm{aff}}(\boldsymbol n,\boldsymbol u)
=
\min_{\substack{
K\text{ origin-symmetric star body}\\
\operatorname{vol}_n(K)=\omega_n
}}
\Tr(\Gamma_K^s\gamma)
\end{equation*}
by Lemma~\ref{l:affine_trace_indentity}, we obtain Theorem~\ref{t:LT}.

This paper is organized as follows. In the preliminaries, Section~\ref{sec:prelim}, we list some facts about fractional Sobolev spaces, fractional $L^2$ projection bodies, and we prove some basic properties of the affine Lieb-Thirring energy. In Section~\ref{sec:lp_theorem}, we prove Theorem~\ref{t:LT1}, which concerns $s=1$. In Section~\ref{sec:single}, we prove in Theorem~\ref{t:one} the advertised sharp inequality for a single orbital. In Section~\ref{sec:main}, we prove Theorem~\ref{t:LT}, which concerns $0<s<1$ and $p\geq 1$, via the anisotropic operator $\Gamma_K^s$ and moment lifting. In Section~\ref{sec:small_p}, we establish anisotropic Lieb-Thirring inequalities for $\Gamma_K^s$ in the regime $0\leq p<1$.

\section{Preliminaries}
\label{sec:prelim}
\subsection{Fractional Sobolev Spaces}
\label{sec:fractional}
For $s>0$, the kinetic energy operator $(-\Delta)^s$ has a formal square root $(-\Delta)^\frac{s}{2}$ and is self-adjoint; ergo,
\begin{align*}
    \langle u,(-\Delta)^s u\rangle&=\langle (-\Delta)^\frac{s}{2}u,(-\Delta)^\frac{s}{2} u\rangle =\|(-\Delta)^{s/2} u\|_{L^2}^2.
\end{align*}
Here $u$ belongs to an appropriate subspace of $L^2(\R^n)$, which we will clarify shortly. For the moment, we turn to describing the quantity $\|(-\Delta)^{s/2} u\|_{L^2}^2$. We denote by 
\[
\hat u(\xi)=(2\pi)^{-n/2}\int_{\R^n}e^{-i\langle x,\xi\rangle}u(x)dx
\]
the Fourier transform of $u\in L^2(\R^n)$. For $s>0$, we utilize the Fourier-analytic definition of the fractional Laplacian
\[
\|(-\Delta)^{s/2} u\|_{L^2}^2 = \int_{\R^n}|\xi|^{2s}|\hat u(\xi)|^2 d\xi.
\]
The fractional Sobolev space $H^s(\R^n)$ can be defined via this Fourier representation:
\[
H^s(\R^n):=\left\{u\in L^2(\R^n):\int_{\R^n}|\xi|^{2s}|\hat u(\xi)|^2d\xi < \infty\right\}.
\]
This space is equipped with the norm
\[
\|u\|_{H^s}^2=\|u\|_{L^2}^2+\|(-\Delta)^{s/2} u\|_{L^2}^2=\int_{\R^n}(1+|\xi|^{2s})|\hat u(\xi)|^2d\xi.
\]
When $0<s<1$, it turns out that (see, e.g., \cite[Appendix A]{FR18}), for $u\in H^s(\R^n)$,
\begin{equation}
\label{eq:fractional_laplacian_action}
\|(-\Delta)^{s/2} u\|_{L^2}^2 = b_{n,s}\int_{\R^n}\int_{\R^n}\frac{|u(x)-u(y)|^2}{|x-y|^{n+2s}}dxdy,
\end{equation}
where 
\begin{equation}
\label{eq:b_def}
b_{n,s}=\frac{\Gamma(1+2s)}{m_{n,2s}}\frac{\sin(\pi s)}{n\omega_n \pi}=s\sin(\pi s)\frac{\Gamma(2s)\Gamma\left(\frac{n}{2}+s\right)}{\Gamma(s+\frac{1}{2})\pi^{\frac{n+1}{2}}}.
\end{equation}

The fractional $L^2$ Sobolev inequality states, for $0<s<1$ and $n\geq 2$, that for every $u\in H^s(\R^n)$,
\begin{equation}
\label{eq:fractional_sobolev}
\|u\|_{L^\frac{2n}{n-2 s}}^2 \leq \sigma_{n, s} \int_{\mathbb{R}^n} \int_{\mathbb{R}^n} \frac{|u(x)-u(y)|^2}{|x-y|^{n+2 s}} \mathrm{~d} x \mathrm{~d} y =\frac{\sigma_{n,s}}{b_{n,s}}\|(-\Delta)^\frac{s}{2} u\|_{L^2}^2,
\end{equation}
with the sharp constant 
\begin{equation}
\label{eq:ratio_of_constant}
\sigma_{n,s}=\frac{1}{(4\pi)^{s}}\frac{\Gamma\left(\frac{n}{2}-s\right)}{\Gamma\left(\frac{n}{2}+s\right)}\left(\frac{\Gamma(n)}{\Gamma(\frac{n}{2})}\right)^\frac{2s}{n} b_{n,s}.
\end{equation}

More generally, we say a self-adjoint operator $T$ on $L^2(\R^n)$ is nonnegative if $\langle u,Tu\rangle\geq 0$ for every $u$ in its domain. We write $T\geq 0$. Such an operator has a nonnegative self-adjoint square root $T^\frac{1}{2}$. We set
\[
\mathcal{D}(T)=\operatorname{Dom}(T^\frac{1}{2})=\left\{u\in L^2(\R^n):\langle u,Tu\rangle <\infty\right\},
\]
for the form domain of $T$ and, for $u\in\mathcal{D}(T)$, observe that
\[
\langle u,Tu\rangle:= \langle T^\frac{1}{2}u,T^\frac{1}{2}u\rangle = \|T^\frac{1}{2}u\|_{L^2}^2 \geq 0.
\]
We say an operator $T$ on $L^2$ is admissible if it is self-adjoint and nonnegative. As usual, for a self-adjoint operator $A$ with discrete negative spectrum, we write
\[
\sum_j|\lambda_j|^p=\Tr(A)_-^p=\Tr((A_-)^p),
\]
where $\{\lambda_j\}$ denotes the negative eigenvalues of $A$, counted with multiplicity.

\subsection{Affine Geometry of Sets}
For a measurable set $\Omega\subset \R^n$, we define its characteristic function
\[
\chi_\Omega(x)=\begin{cases}
    1, &x\in \Omega,
    \\
    0, & x\notin \Omega.
\end{cases}
\]
We now introduce some geometric terms from the $L^p$ Brunn-Minkowski theory. We say a compact set $L\subset \R^n$ is star-shaped if $o\in L$ and if $x\in L$ implies $[o,x] \subset L$. The radial function of a compact, star-shaped set is 
\[
\rho_L(\theta)=\sup\{t\geq 0: t\theta \in L\}, \qquad \theta\in\s^{n-1},
\]
which, geometrically, is the distance from the origin to $\partial L$ in the direction $\theta$. For $z\in \R^n$ not the origin, we set $\rho_L(z)=|z|^{-1}\rho_L\left(\frac{z}{|z|}\right)$. 

By polar coordinate integration, if $L$ is a compact, star-shaped set and $f:L\to\R_+$ is measurable, then
\begin{equation}
    \label{eq:og_polar_coordinates}
    \int_L f(x)dx=n\omega_n\int_{\s^{n-1}}\int_0^{\rho_L(\theta)}f(r\theta)r^{n-1}dr\,d\sigma_n(\theta).
\end{equation}
In particular, taking $f\equiv 1$ shows that the volume of $L$ is given by
\begin{equation}
\label{eq:polar_coordinates}
\vol_n(L)=\omega_n\int_{\s^{n-1}}\rho_L(\theta)^nd\sigma_n(\theta).
\end{equation}
We say $M\subset \R^n$ is a \textit{star body} if it is a compact, star-shaped set with non-empty interior whose radial function is continuous and positive on $\s^{n-1}$.

Recall for an origin-symmetric star body $K\subset \R^n$ and $q>0$, its polar $L^q$ centroid body $\Gamma^\circ_q K$ is the origin-symmetric star body given by the radial function
\begin{equation}
\label{eq:polar_centroid}
\rho_{\Gamma^\circ_q K}(\theta) = \left(\frac{n+q}{nm_{n,q}}\frac{1}{\vol_n(K)}\int_K|\langle \theta,y\rangle|^q dy\right)^{-\frac{1}{q}}, \qquad \theta\in \s^{n-1}.
\end{equation}
This normalization is chosen so that $\Gamma^\circ_q \B=\B$. Moreover, if $K$ is convex, then so too is $\Gamma^\circ_q K$ \cite{BG09}. Then, the $L^q$ Blaschke-Santal\'o inequality asserts that, if $\vol_n(K)=\omega_n$, then
\begin{equation}
    \label{eq:PBS}
    \vol_n(\Gamma^\circ_q K) \leq \omega_n.
\end{equation}
This inequality was proven by E. Lutwak and G. Zhang \cite{LZ97} for $q\geq 1$ when $K$ is convex and, in this generality, by R. Adamczak, G. Paouris, P. Pivovarov, and P. Simanjuntak \cite[Theorem 2.2]{APPS24}.

Let $f:\R^n\to \R_+$ be measurable, not identically zero, with maximum at the origin and with the origin in the interior of its support. Then, K. Ball \cite{Ball88} introduced for $\alpha>0$ its $\alpha$th Ball body $K_\alpha(f)\subset \R^n$ as the star-shaped set whose radial function is given by
\begin{equation}
\label{eq:ball_body}
\rho_{K_\alpha(f)}(\theta)=\left(\frac{\alpha}{f(o)}\int_0^\infty f(r\theta)r^{\alpha-1}dr\right)^\frac{1}{\alpha}, \qquad \alpha>0.
\end{equation}
In his original work, K. Ball was interested in $f$ as above that were also integrable, upper semi-continuous and logarithmically concave functions. In this case, the integral defining \eqref{eq:ball_body} is finite and positive, because such functions are dominated by an exponential; it also readily follows that $K_\alpha(f)$ is a star body. Moreover, he established that $K_\alpha(f)$ is a \textit{convex body} (compact, convex set with non-empty interior) in this instance. 

An appropriate extension of this fact to $\alpha \in (-1,0)$ was introduced by the author in \cite{DL26,LMU25}: for $\theta\in \s^{n-1}$,
\begin{equation}
\label{eq:neg_ball}
\rho_{K_\alpha(f)}(\theta)=\left(\frac{\alpha}{f(o)}\int_0^\infty (f(r\theta)-f(o))r^{\alpha-1}dr\right)^\frac{1}{\alpha}, \qquad -1<\alpha<0,
\end{equation}
and again, the sets $K_\alpha(f)$ are convex bodies when $f$ is integrable, upper semi-continuous and logarithmically concave. Notice that we may use \eqref{eq:neg_ball} for $\alpha\in (-2,0)$, whenever the integral is well-defined (i.e., positive and finite in absolute value).

In \cite{HL24}, J. Haddad and M. Ludwig introduced fractional $L^2$ polar projection bodies for functions in $H^s(\R^n)$. We describe them here, illustrating that they arise naturally as part of the Ball body framework for negative exponents. We define the $L^2$ covariogram of a nonnegative function $u\in L^2(\R^n)$ by 
\begin{equation}
C_u(z)=\int_{\R^n}u(x+z)u(x)dx.
\label{eq:L_2_covario}
\end{equation}
For $u\in H^s(\R^n)$ not identically zero and $0<s<1$, the \textit{$s$th-fractional $L^2$ polar projection body} of $u$ is the star-shaped set 
\[
\Pi_2^{\ast,s} u =\left(\frac{s}{\|u\|_{L^2}^2}\right)^{\frac{1}{2s}}K_{-2s}(C_u).
\]
Since $$C_u(o)=\|u\|_{L^2}^2=\int_{\R^n}u(x)^2dx=\int_{\R^n}u(x+z)^2dx, \qquad z \in \R^n,$$
we have
\begin{align*}
    C_u(o)-C_u(z) &=\frac{1}{2}\int_{\R^n}\left(u(x)^2+u(x+z)^2-2u(x)u(x+z)\right)dx
    \\
    &=\frac{1}{2}\int_{\R^n}|u(x+z)-u(x)|^2dx.
\end{align*}
Moreover, it follows from the definition that $\rho_{cL}=c\rho_L, \,c>0$ for star-shaped $L$. The radial functions of the star-shaped sets $\Pi_2^{\ast,s} u$ therefore satisfy, for $\theta\in\s^{n-1}$,
\begin{equation}
\label{eq:l2_fractional_projection}
    \rho_{\Pi_2^{\ast,s} u}(\theta)=\left(\int_0^\infty r^{-2s-1}\int_{\R^n}|u(x+r\theta)-u(x)|^2dx \,dr\right)^{-\frac{1}{2s}},
\end{equation}
which is precisely how they were defined on \cite[Page 1093]{HL24}. This formula clarifies that $\Pi_2^{\ast,s}u$ is still well-defined when $u$ takes on complex values, interpreting $|\cdot|$ as the modulus on $\mathbb{C}$ and using \eqref{eq:l2_fractional_projection} as the definition. 

As a historical aside, let $0<s<\frac{1}{2}$. For a convex body $K\subset\R^n$, the sets $\Pi_2^{\ast,s} u$ recover, up to a dilate, $R_{-(2s)} K$, the radial $p$th mean body of $K$ with $p=-2s$, by R. Gardner and G. Zhang \cite{GZ98} with the choice $u=\chi_K$.

For a measurable function $f: \s^{n-1}\to \R_+$ and $\alpha\in \R,\, \alpha\neq 0$, we write its $\alpha$th moment with respect to the Haar probability measure
\[
\|f\|_{L^\alpha(\s^{n-1})}=\left(\int_{\s^{n-1}}f(\theta)^\alpha d\sigma_n(\theta)\right)^\frac{1}{\alpha}.
\]
We need the following relation between the moments of the radial function of $\Pi_2^{\ast,s} u$ and the action of the fractional Laplacian $(-\Delta)^s$.
\begin{lem}
\label{l:relate}
    Let $0<s<1$ and $u\in H^s(\R^n)$ not zero. Then, 
    \[
\|(-\Delta)^{s/2} u\|_{L^2}^2=n\,\omega_n\,b_{n,s}\|\rho_{\Pi_2^{\ast,s} u}\|_{L^{-2s}(\s^{n-1})}^{-2s}.
\]
\end{lem}
\begin{proof}
Observe that
\begin{align*}
   \|\rho_{\Pi_2^{\ast,s} u}\|_{L^{-2s}(\s^{n-1})}^{-2s} &= \int_{\s^{n-1}}\rho_{\Pi_2^{\ast,s} u}(\theta)^{-2s} d\sigma_n(\theta)
   \\
   &=\int_{\mathbb S^{n-1}}\int_0^\infty r^{-1-2s}\int_{\R^n}|u(x+r\theta)-u(x)|^2\,dx\,dr\,d\sigma_n(\theta)
   \\
   &=\frac{1}{n\omega_n}\int_{\R^n}\int_{\R^n}\frac{|u(x)-u(x+z)|^2}{|z|^{n+2s}}dxdz
   \\
   &=\frac{1}{n\omega_n}\int_{\R^n}\int_{\R^n}\frac{|u(x)-u(y)|^2}{|x-y|^{n+2s}}dxdy.
\end{align*}
In light of the above computation and \eqref{eq:fractional_laplacian_action}, we arrive at the identity.
\end{proof}

We will need yet another representation of the fractional $L^2$ polar projection bodies. Recall Plancherel's theorem, for $v\in L^2(\R^n)$,
\begin{equation}
\label{eq:plancherel}
\int_{\R^n}|v(x)|^2\,dx = \int_{\R^n}|\widehat v(\xi)|^2\,d\xi.
\end{equation}
\begin{prop}
\label{p:plancherel}
    Let $0<s<1$ and $\theta\in\s^{n-1}$. Then, for every complex-valued $u\in L^2(\R^n)$,
    \begin{align*}
\int_0^\infty  t^{-1-2s} 
&\int_{\R^n} 
|u(x+t\theta)-u(x)|^2\,dx\,dt
\\
&=
\frac{\pi}{\sin(\pi s)}\frac{1}{\Gamma(1+2s)}
\int_{\R^n}
|\langle\theta,\xi\rangle|^{2s}|\widehat u(\xi)|^2\,d\xi.
\end{align*}
In particular, both sides are finite whenever $u\in H^s(\R^n)$.
\end{prop}
\begin{proof}
Recall that the Fourier transform of a translate of an $L^2$ function corresponds, by a variable substitution, to multiplication by a phase shift
\[
\widehat{u(\cdot+t\theta)}(\xi)=
\frac{1}{(2\pi)^\frac{n}{2}}
\int_{\R^n}e^{-i\langle x,\xi\rangle}u(x+t\theta)\,dx=
e^{it \langle \theta,\xi\rangle}\widehat u(\xi).
\]
By linearity, the Fourier transform of $v(x)=u(x+t\theta)-u(x)$ is then
\[
\hat v(\xi)=(e^{it\langle \theta,\xi \rangle}-1)\hat u(\xi).
\]
Thus, by Plancherel’s theorem \eqref{eq:plancherel},
\begin{align*}
\int_{\R^n}|u(x+t\theta)-u(x)|^2\,dx
&=
\int_{\R^n}
|e^{it\langle\theta,\xi\rangle}-1|^2|\widehat u(\xi)|^2\,d\xi\\
&=
2\int_{\R^n}
\bigl(1-\cos(t\langle \theta,\xi\rangle)\bigr)
|\widehat u(\xi)|^2\,d\xi.
\end{align*}
The integrands are nonnegative, so Tonelli’s theorem gives
\begin{equation}
\label{eq:using:planch}
\int_0^\infty\!
\frac{\|u(\cdot+t\theta)-u\|_{L^2}^2}{t^{1+2s}}dt=\!
2\int_{\R^n}
\!\!|\widehat u(\xi)|^2
\left(\!
\int_0^\infty
\frac{1-\cos(t\langle \theta,\xi\rangle)}{t^{1+2s}}dt
\right)\!d\xi.
\end{equation}
For any $\eta\ne0$, the substitution $r=t|\eta|$ yields
\[
2\int_0^\infty
\frac{1-\cos(t\eta)}{t^{1+2s}}\,dt
=
|\eta|^{2s}
\left(
2\int_0^\infty\frac{1-\cos r}{r^{1+2s}}\,dr
\right).
\]
For $\eta=0$, both sides vanish. We now compute the integral involving cosine. Using the fractional derivative representation
\[
r^{-1-2s}
=
\frac{1}{\Gamma(1+2s)}
\int_0^\infty a^{2s}e^{-ar}\,da,
\]
and applying Tonelli again, we obtain
\[
\begin{aligned}
2\int_0^\infty\frac{1-\cos r}{r^{1+2s}}\,dr
&=
\frac{2}{\Gamma(1+2s)}
\int_0^\infty a^{2s}
\left(
\int_0^\infty e^{-ar}(1-\cos r)\,dr
\right)da\\
&=
\frac{2}{\Gamma(1+2s)}
\int_0^\infty
a^{2s}\left(\frac1a-\frac{a}{1+a^2}\right)da\\
&=
\frac{2}{\Gamma(1+2s)}
\int_0^\infty\frac{a^{2s-1}}{1+a^2}\,da.
\end{aligned}
\]
With the variable substitution $z=a^2$, this becomes
\begin{align*}
2\int_0^\infty\frac{1-\cos r}{r^{1+2s}}\,dr
&=
\frac{1}{\Gamma(1+2s)}
\int_0^\infty\frac{z^{s-1}}{1+z}\,dz
\\
&=
\frac{\Gamma(s)\Gamma(1-s)}{\Gamma(1+2s)}
=
\frac{\pi}{\sin(\pi s)}\frac{1}{\Gamma(1+2s)},
\end{align*}
where the last two steps use the beta function and Euler’s reflection formula.

Substituting this into \eqref{eq:using:planch} proves the claimed identity. Finally, when $u\in H^s(\R^n)$,
\[
\int_{\R^n}
|\langle\theta,\xi\rangle|^{2s}|\widehat u(\xi)|^2\,d\xi
\le
\int_{\R^n}
|\xi|^{2s}|\widehat u(\xi)|^2\,d\xi
<\infty,
\]
which proves the finiteness assertion.
\end{proof}

In light of Lemma~\ref{l:relate}, the fractional $L^2$ Sobolev inequality \eqref{eq:fractional_sobolev} admits the geometric representation, for $0<s<1$ and $u\in H^s(\R^n)$,
\[
\|u\|_{L^\frac{2n}{n-2 s}}^2 \leq n\omega_n\sigma_{n, s} \|\rho_{\Pi_2^{\ast,s} u}\|_{L^{-2s}(\s^{n-1})}^{-2s}.
\]
Building upon this, J. Haddad and M. Ludwig proved in \cite[Theorem 1]{HL24} their affine fractional $L^2$ Sobolev inequality: under the same assumptions,
\begin{equation}
\label{eq:lp_fractional_affine_sobolev}
\|u\|_{L^\frac{2n}{n-2 s}}^2 \leq \sigma_{n, s} n \omega_n^{\frac{n+2 s}{n}}\vol_n(\Pi_2^{*, s} u)^{-\frac{2 s}{n}} \leq n\omega_n\sigma_{n, s} \|\rho_{\Pi_2^{\ast,s} u}\|_{L^{-2s}(\s^{n-1})}^{-2s}
\end{equation}

\subsection{Affine Geometry of Systems}

For $\alpha\in\R$, $\alpha\neq 0$, the $L^\alpha$ radial sum $L \bigoplus^{(\alpha)} M$ of compact, star-shaped sets $L,M\subset \R^n$ is
\[
\rho_{L \bigoplus^{(\alpha)} M}=\left(\rho_L^\alpha+\rho_M^\alpha\right)^\frac{1}{\alpha}.
\]
For a countable (potentially infinite) collection of star-shaped sets $L_j$, we then (formally) define $\bigoplus_j^{(\alpha)} L_j$ by
\[
\rho_{\bigoplus_j^{(\alpha)}L_j}=\left(\sum_j \rho_{L_j}^\alpha\right)^\frac{1}{\alpha}.
\]
We emphasize that we do not claim any pointwise convergence of the sum when it is infinite; the sum is only a genuine iteration of $L^\alpha$ radial sums for a finite number of summands.

With this notion, we define for $0<s<1$ the fractional $L^2$ polar projection body $\Pi^{\ast,s}_2(\boldsymbol  n,\boldsymbol u)$ of the system $(\boldsymbol  n,\boldsymbol u)$ as 
\begin{equation}
\Pi^{\ast,s}_2(\boldsymbol  n,\boldsymbol u)=\bigoplus_j^{(-2s)} n_j^{-\frac{1}{2s}}\Pi_2^{\ast,s} u_j,
\label{eq:fractional_proj_system}
\end{equation}
i.e., its radial function satisfies, by Proposition~\ref{p:plancherel} and \eqref{eq:l2_fractional_projection},
\begin{equation}
\label{eq:fractional_body_system}
\begin{split}
\rho_{\Pi^{\ast,s}_2(\boldsymbol  n,\boldsymbol u)}^{-2s} &= \sum_j\rho_{n_j^{-\frac{1}{2s}}\Pi_2^{\ast,s} u_j}^{-2s}
\\
&=\sum_j \,n_j\, \rho_{\Pi_2^{\ast,s} u_j}^{-2s}
\\
&=\sum_j \,n_j\, \int_0^\infty  t^{-1-2s} 
\int_{\R^n} 
|u_j(x+t\theta)-u_j(x)|^2\,dx\,dt
\\
&=\frac{\pi}{\sin(\pi s)}\frac{1}{\Gamma(1+2s)}\sum_{j}n_j\int_{\R^n}|\langle \cdot,\xi \rangle|^{2s} |\hat{u_j}(\xi)|^2 d\xi 
\\
&= \frac{\pi}{\sin(\pi s)}\frac{1}{\Gamma(1+2s)}\rho_s,
\end{split}
\end{equation}
where $\rho_s$ is the affine density function from \eqref{eq:affine_rho} appearing in the affine energy \eqref{eq:affine_energy}. 

We are now in a position to show that the affine energy is smaller than the trace. Recall that a measurable function $u:\R^n\to \C$ is radial if $u(x)=\psi(|x|)$ for a measurable function $\psi:\R_+\to \C$.
\begin{prop}
\label{p:affine_inequality}
     Let $s\in (0,1]$, let $\boldsymbol u=\{u_j\}_j\subset H^s(\R^n)$ be orthonormal in $L^2(\R^n)$, and let $\boldsymbol n=(n_j)_j\subset (0,1]$. Then,
     \[
     \mathcal E_s^{\mathrm{aff}}(\boldsymbol n,\boldsymbol u) \leq \Tr((-\Delta)^s\gamma).
     \]
     When $\Tr((-\Delta)^s\gamma)<\infty$, there is equality if and only if the affine particle density function \eqref{eq:affine_rho} is constant almost everywhere on $\s^{n-1}$. This occurs, for example, when each $u_j$ is radial.
\end{prop}
\begin{proof}
    The case $s=1$ follows immediately from \eqref{eq:simple}. Henceforth, assume $0<s<1$. We may also assume that the system has finite rank $N$; the general case follows by monotonicity. By Jensen's inequality and the definition \eqref{eq:affine_energy}, we have
    \[
    \mathcal E_s^{\mathrm{aff}}(\boldsymbol n,\boldsymbol u)
\leq
\frac1{m_{n,2s}}\int_{\s^{n-1}}\rho_s(\theta)\,d\sigma_n(\theta)
.
\]
Thus, by \eqref{eq:fractional_body_system} and Lemma~\ref{l:relate}
\begin{align*}
    \mathcal E_s^{\mathrm{aff}}(\boldsymbol n,\boldsymbol u)
&\leq
\frac{\Gamma(1+2s)}{m_{n,2s}}\frac{\sin(\pi s)}{\pi}\int_{\s^{n-1}}\left(\sum_{j=1}^N \,n_j\, \rho_{\Pi_2^{\ast,s} u_j}^{-2s}\right)\,d\sigma_n(\theta)
\\
&=\frac{\Gamma(1+2s)}{m_{n,2s}}\frac{\sin(\pi s)}{\pi}\sum_{j=1}^N \,n_j\, \|\rho_{\Pi_2^{\ast,s} u_j}\|_{L^{-2s}(\s^{n-1})}^{-2s}
\\
&=\frac{\Gamma(1+2s)}{b_{n,s}m_{n,2s}}\frac{\sin(\pi s)}{n\omega_n \pi}\sum_{j=1}^N \,n_j\,\|(-\Delta)^{s/2} u_j\|_{L^2}^2
\\
&=\sum_{j=1}^N \,n_j\,\|(-\Delta)^{s/2} u_j\|_{L^2}^2=\Tr\bigl((-\Delta)^s\gamma\bigr),
\end{align*}
where we inserted the definition \eqref{eq:b_def} of $b_{n,s}$. For the equality conditions, $\rho_s$ must be constant almost everywhere. Notice that, if $u\in H^s(\R^n)$ is radial, then so too is $\hat{u}$. Consequently, by polar coordinates, writing $\hat u=\psi(|\cdot|)$,
\[
\int_{\R^n}|\langle \theta,\xi \rangle|^{2s} |\hat{u}(\xi)|^2 d\xi = n\omega_n \int_{\s^{n-1}}|\langle \theta,z \rangle|^{2s}d\sigma_n(z)\int_0^\infty r^{n+2s-1}|\psi(r)|^2dr,
\]
and the first integral is independent of $\theta$ by the rotational invariance of the Haar measure. This shows that, if each $u_j$ is radial, then, $\rho_s$ is a constant on $\s^{n-1}$, and so there is equality in this instance.
\end{proof}

Next, we establish the affine invariance of the energy.
\begin{prop}
\label{p:affine_invariance}
     Let $s\in (0,1]$, let $\boldsymbol u=\{u_j\}_j\subset H^s(\R^n)$ be orthonormal in $L^2(\R^n)$, and let $\boldsymbol n=(n_j)_j\subset (0,1]$. For $\phi \in \operatorname{SL}(n)$, write $\boldsymbol u\circ \varphi=\{u_j\circ \varphi\}$. Then,
     \[
\mathcal{E}_s^{\operatorname{aff}}(\boldsymbol n,\boldsymbol u)=\mathcal{E}_s^{\operatorname{aff}}(\boldsymbol n,\boldsymbol u\circ \varphi), \qquad \phi\in \operatorname{SL}(n).
\]
\end{prop}
We will prove the above proposition and Corollary~\ref{c:geo_inequality} simultaneously.
\begin{proof}[Proof of Proposition~\ref{p:affine_invariance} and Corollary~\ref{c:geo_inequality}]
If $s=1$, the affine invariance follows from \eqref{eq:simple}. Henceforth, assume $0<s<1$. It follows by definition that the fractional $L^2$ polar projection body is $\operatorname{SL}(n)$ contravariant: for $f\in H^s(\R^n)$,
\[
\Pi_2^{*, s}\left(f \circ \phi\right)=\phi^{-1} \Pi_2^{*, s} f, \qquad \varphi\in \operatorname{SL}(n).
\]
Moreover, observe that, for a compact, star-shaped set $L\subset \R^n$ and $x\in \R^n$ not the origin,
\[
\rho_{\varphi^{-1}L}(x)=\sup\{t>0:tx\in \varphi^{-1}L\} = \sup\{t>0:t\varphi x\in L\}=\rho_L(\varphi x).
\]
In particular, we deduce that, for $u_1,u_2\in H^s(\R^n)$ and $n_1,n_2\in (0,1]$,
\begin{align*}
\rho_{\Pi_2^{*, s}((n_1,n_2),\{u_1\circ \phi,u_2\circ\phi\})}(x)^{-2s}&=n_1\, \rho_{\Pi_2^{\ast,s} (u_1\circ\varphi)}^{-2s}(x)+n_2\, \rho_{\Pi_2^{\ast,s} (u_2\circ\varphi)}^{-2s}(x)
\\
&=n_1\, \rho_{\varphi^{-1}\Pi_2^{\ast,s} (u_1)}^{-2s}(x)+n_2\, \rho_{\varphi^{-1}\Pi_2^{\ast,s} (u_2)}^{-2s}(x)
\\
&=n_1\, \rho_{\Pi_2^{\ast,s} u_1}^{-2s}(\varphi x)+n_2\, \rho_{\Pi_2^{\ast,s} u_2}^{-2s}(\varphi x)
\\
&=\rho_{\Pi_2^{*, s}((n_1,n_2),\{u_1,u_2\})}(\varphi x)^{-2s}
\\
&=\rho_{\varphi^{-1}\Pi_2^{*, s}((n_1,n_2),\{u_1,u_2\})}(x)^{-2s}.
\end{align*}
That is, $\Pi_2^{*, s}((n_1,n_2),\{u_1\circ \phi,u_2\circ\phi\})=\varphi^{-1}\Pi_2^{*, s}((n_1,n_2),\{u_1,u_2\})$. By induction, we deduce that the fractional $L^2$ polar projection bodies of a system $(\boldsymbol n,\boldsymbol u)$ are also $\operatorname{SL}(n)$ contravariant:
\[
\Pi_2^{*, s}(\boldsymbol n,\boldsymbol u\circ \varphi)=\varphi^{-1}\Pi_2^{*, s}(\boldsymbol n,\boldsymbol u), \qquad \varphi \in \operatorname{SL}(n).
\]

Next, we derive from \eqref{eq:fractional_body_system} and \eqref{eq:b_def}
\begin{equation}
\label{eq:affine_energy_integral_relation}
\begin{split}
    \mathcal E_s^{\mathrm{aff}}(\boldsymbol n,\boldsymbol u)&=\frac1{m_{n,2s}}\left(\int_{\s^{n-1}}\rho_s(\theta)^{-\frac{n}{2s}}\,d\sigma_n(\theta)\right)^{-\frac{2s}{n}}
    \\
    &= \frac{\sin(\pi s)}{\pi}\frac{\Gamma(1+2s)}{m_{n,2s}}\left(\int_{\s^{n-1}}\rho_{\Pi^{\ast,s}_2(\boldsymbol  n,\boldsymbol u)}(\theta)^{n}\,d\sigma_n(\theta)\right)^{-\frac{2s}{n}}
    \\
    &=n\omega_nb_{n,s}\left(\int_{\s^{n-1}}\rho_{\Pi^{\ast,s}_2(\boldsymbol  n,\boldsymbol u)}(\theta)^{n}\,d\sigma_n(\theta)\right)^{-\frac{2s}{n}}.
\end{split}
\end{equation}
Utilizing \eqref{eq:polar_coordinates}, we have the formula
\begin{equation}
\label{eq:affine_volume_relate}
      \mathcal E_s^{\mathrm{aff}}(\boldsymbol n,\boldsymbol u)=n\omega_n^\frac{n+2s}{n}b_{n,s}\vol_n(\Pi^{\ast,s}_2(\boldsymbol  n,\boldsymbol u))^{-\frac{2s}{n}}.
\end{equation}
Both the claimed invariance, from the above revelations, and the geometric inequality, from Theorem~\ref{t:LT}, follow.
\end{proof}

\section{The Laplacian Theorem}
\label{sec:lp_theorem}
This section is dedicated to proving Theorem~\ref{t:LT1}.  We start by establishing the representation \eqref{eq:simple}. Suppose for a moment our system has finite rank $N$. In this case,
\[
\Tr((-\Delta)\gamma) = \sum_{j=1}^Nn_j\|\nabla u_j\|_{L^2}^2.
\]
We define the $n\times n$ matrix $M$ whose $(i,k)$th entry, $i,k\in\{1,\dots,n\}$, is
\[
M_{ik}=\operatorname{Re}\sum_{j=1}^Nn_j\int_{\R^n}\left(\frac{\partial}{\partial x_i}u_j(x)\right)\, \overline{\left(\frac{\partial}{\partial x_k}u_j(x)\right)} dx.
\]
Then, for every $\theta\in \s^{n-1}$,
\begin{align*}
\langle \theta, M\theta\rangle &=\operatorname{Re}\sum_{j=1}^Nn_j\int_{\R^n}\left(\sum_{i=1}^n\theta_i\frac{\partial}{\partial x_i}u_j(x)\right)\, \overline{\left(\sum_{k=1}^n\theta_k\frac{\partial}{\partial x_k}u_j(x)\right)} dx 
\\
&= \sum_{j=1}^N n_j\int_{\R^n}|\langle \theta,\nabla u_j(x)\rangle|^2 dx
\\
&=\sum_{j=1}^Nn_j\|\langle \theta,\nabla u_j \rangle\|_{L^2}^2.
\end{align*}
Thus, $M$ is positive definite. By an application of Plancherel's theorem \eqref{eq:plancherel}, for $u\in H^1(\R^n)$,
\[
\int_{\R^n}|\langle \theta,\xi \rangle|^{2} |\hat{u}(\xi)|^2 d\xi = \|\langle \nabla u,\theta\rangle\|_{L^2}^2.
\]
In particular,
\[
\langle \theta,M\theta\rangle =\sum_{j=1}^Nn_j\int_{\R^n}|\langle \theta,\xi \rangle|^{2} |\hat{u_j}(\xi)|^2 d\xi = \rho_1(\theta)
\]

The affine Lieb-Thirring energy \eqref{eq:affine_energy_first} is therefore
\begin{equation}
\label{eq:first_affine_energy}
\mathcal E_1^{\mathrm{aff}}(\boldsymbol n,\boldsymbol u)
=n
\left(
\int_{\s^{n-1}}
\langle \theta,M\theta\rangle^{-\frac{n}{2}}\,d\sigma_n(\theta)
\right)^{-\frac{2}{n}}.
\end{equation}
We define the ellipsoid
\[
E=\{x\in\R^n:\langle x,Mx\rangle \leq 1\}=M^{-\frac{1}{2}}\B.
\]
On one hand, we have $\vol_n(E)=\vol_n(M^{-\frac{1}{2}}\B)=|\operatorname{det} M|^{-\frac{1}{2}}\omega_n$. On the other hand, the radial function of $E$ is precisely $\rho_E(\theta)=\langle \theta,M\theta\rangle^{-\frac{1}{2}}$. By \eqref{eq:polar_coordinates},
\[
\vol_n(E) = \omega_n \int_{\s^{n-1}}\langle \theta,M\theta\rangle^{-\frac{n}{2}}d\sigma_n(\theta).
\]
It follows that
\[
|\operatorname{det} M|^{-\frac{1}{2}} =  \int_{\s^{n-1}}\langle \theta,M\theta\rangle^{-\frac{n}{2}}d\sigma_n(\theta).
\]
Inserting this value into \eqref{eq:first_affine_energy} yields
\begin{equation}
\label{eq:energy_matrix_id}
\mathcal E_1^{\mathrm{aff}}(\boldsymbol n,\boldsymbol u)=n|\operatorname{det} M|^{\frac{1}{n}}
\end{equation}
Moreover, by Fubini's theorem,
\[
\Tr M= \sum_{i=1}^n \langle e_i,Me_i\rangle=\sum_{j=1}^Nn_j\sum_{i=1}^n\|(\nabla u_j)_i\|_{L^2}^2=\Tr((-\Delta)\gamma).
\]

Let $\varphi\in \operatorname{SL}(n)$. If $\boldsymbol u=\{u_j\}$, then we write $\boldsymbol u \circ \varphi$ for the system where each $u_j$ is replaced by $u_j\circ \varphi$. We write $M_\varphi$ for the matrix constructed as above, but with the $u_j$'s replaced by the $u_j\circ \varphi$'s; so $M=M_{I_n}$. We also write $\gamma_\varphi$ for the particle density matrix associated with the $u_j\circ \varphi$'s; so, $\gamma=\gamma_{I_n}$. Notice that $\nabla (u_j\circ \varphi)(x)=\varphi^T \nabla u_j(\varphi x)$. Then we can verify that
\[
M_\varphi=\varphi^TM\varphi, \qquad \Tr((-\Delta) \gamma_\varphi)=\Tr(M_\varphi)=\Tr(\varphi^TM\varphi).
\]
Let $\mu_1,\dots,\mu_n>0$ be the eigenvalues of $\varphi^TM\varphi$. Then, the inequality for arithmetic and geometric means, and the fact that $\det \varphi=1$, gives
\begin{align*}
\Tr(\varphi^TM\varphi) &=\sum_{i=1}^n \mu_i \geq n \prod_{i=1}^n\mu_i^\frac{1}{n}
\\
&=n|\det(\varphi^TM\varphi)|^\frac{1}{n}
\\
&=n|\det M|^\frac{1}{n} 
\\
&= \mathcal E_1^{\mathrm{aff}}(\boldsymbol n,\boldsymbol u).
\end{align*}
Finally, there is equality for $\varphi=|\det M|^\frac{1}{2n}M^{-\frac{1}{2}}$. Consequently,
\[
\mathcal E_1^{\mathrm{aff}}(\boldsymbol n,\boldsymbol u)=\min_{\varphi\in SL(n)}\Tr(\varphi^TM\varphi)= \min_{\varphi\in SL(n)}\sum_{j=1}^Nn_j\|\nabla (u_j\circ \varphi)\|_{L^2}^2.
\]
This establishes \eqref{eq:simple} for a system of finite rank $N$. For the general case, first suppose that $\Tr(-\Delta\gamma)<\infty$. Letting $M_N$ be the matrix corresponding to the first $N$ orbitals, and $(\boldsymbol{n},\boldsymbol{u})_N$ the corresponding sub-system, we have $M_N\to M>0$ as $N\to \infty$. By dominated convergence and continuity of the determinant, the formulas \eqref{eq:first_affine_energy} and \eqref{eq:energy_matrix_id} still hold, and
\begin{align*}
\lim_{N\to\infty}
\min_{\varphi\in\operatorname{SL}(n)}
\Tr(\varphi^TM_N\varphi)
&=\lim_{N\to\infty}
\mathcal E_1^{\mathrm{aff}}(\boldsymbol n,\boldsymbol u)_N
\\
&=\lim_{N\to\infty}n|\det M_N|^\frac{1}{n}
\\
&=n|\det M|^\frac{1}{n}
=\mathcal E_1^{\mathrm{aff}}(\boldsymbol n,\boldsymbol u).
\end{align*}
On the other hand, choose $\varphi_N=|\det M_N|^\frac{1}{2n}M_N^{-\frac{1}{2}} \in\operatorname{SL}(n)$, which attains the minimum for $M_N$.
Then
\[
\lim_{N\to\infty}\varphi_N
=
|\det M|^\frac{1}{2n}M^{-\frac{1}{2}}
=:\varphi_\star.
\]
Since $\varphi_\star^TM\varphi_\star=|\det M|^\frac{1}{n}I_n$, the same arithmetic--geometric mean argument shows that $\varphi_\star$ attains the minimum for $M$. Consequently,
\[
\inf_{\varphi\in\operatorname{SL}(n)}\Tr(\varphi^TM\varphi)
=
\lim_{N\to\infty}
\min_{\varphi\in\operatorname{SL}(n)}\Tr(\varphi^TM_N\varphi)=\mathcal E_1^{\mathrm{aff}}(\boldsymbol n,\boldsymbol u).
\]

If $\Tr(-\Delta\gamma)=\infty$, then $M_N\ge M_1\ge cI_n$ for some $c>0$, and hence
\[
\det M_N
\ge \frac{c^{n-1}}{n}\Tr M_N
\longrightarrow\infty.
\]
Dominated convergence in \eqref{eq:first_affine_energy} therefore gives $\mathcal E_1^{\mathrm{aff}}(\boldsymbol n,\boldsymbol u) =\infty$. Moreover, for every fixed $A\in\operatorname{SL}(n)$,
\[
\Tr(-\Delta\gamma_A)
\ge \|A^{-1}\|_{\mathrm{op}}^{-2}\Tr(-\Delta\gamma)
=\infty.
\]
Thus \eqref{eq:simple} also holds in this case.

With this established, we now show that Theorem~\ref{t:LT1} is actually equivalent to \eqref{eq:LT-kinetic}, with the same constant. Notice that if $\rho^\varphi$ is the particle density function associated with $\boldsymbol u \circ \varphi$ (and so, $\rho=\rho^{I_n}$), then, 
\[
\rho^\varphi(x)=
\sum_jn_j|u_j(\varphi x)|^2
=
\rho(\varphi x),
\]
and, therefore, $\|\rho^\varphi\|_{L^q}=\|\rho\|_{L^q}$ for every $q\geq 1$. Thus, we apply \eqref{eq:LT-kinetic} to the system $\boldsymbol u \circ \varphi$ and get, with $\alpha=p+\frac{n}{2}$,
\[
\Tr((-\Delta)\gamma_\varphi)\,
\|\boldsymbol n\|_{\ell^{p'}}^\frac{2p}{n}
\ge
K_{p,n}\|\rho\|_{L^{\alpha'}}^{1+\frac{2p}{n}}
\qquad\text{for every }\varphi\in SL(n).
\]
Taking the infimum over $\varphi$ and using \eqref{eq:simple}, we obtain
\[
\mathcal E_1^{\mathrm{aff}}(\boldsymbol n,\boldsymbol u) \|\boldsymbol n\|_{\ell^{p'}}^\frac{2p}{n}\geq K_{p,n}\|\rho\|_{L^{\alpha'}}^{1+\frac{2p}{n}}
\]
as claimed. Conversely, if we know this inequality, then choosing $\varphi=I_n$ in \eqref{eq:simple} yields $\mathcal E_1^{\mathrm{aff}}(\boldsymbol n,\boldsymbol u) \leq \Tr((-\Delta)\gamma)$, and \eqref{eq:LT-kinetic} follows.

\section{The Fractional Case: A Single Orbital}
\label{sec:single}
In \cite[Proposition 3.1, Theorem 4 and Corollary 2]{FLS16}, it was shown that for $0<s<1$, $p>0$ and $\alpha=p+\frac{n}{2s}$, there exists a sharp constant $0<C_{opt}^{p,n,s}<\infty$ such that, for $f\in H^s(\R^n)$, the fractional Gagliardo–Nirenberg inequality
\begin{equation}
\label{eq:fracGN}
\|f\|_{L^2}^\frac{4sp}{n}\langle f,(-\Delta)^sf\rangle \geq C_{opt}^{p,n,s}\|f\|_{L^{2\alpha^\prime}}^{2+\frac{4sp}{n}}
\end{equation}
holds, and there exists a unique radial function $Q_{p,n,s}:\R^n\to\R_+$ such that equality is obtained only for functions in the family $$U_{p,n,s}=\{c\,Q_{p,n,s}(ax+x_0):\, a>0,\,c\in \C,\,x_0\in\R^n\}.$$
Moreover, $Q_{p,n,s}$ satisfies $(-\Delta)^sQ_{p,n,s}+Q_{p,n,s}=Q_{p,n,s}^{2\alpha^\prime-1}$.

This section is dedicated to establishing the following result, which is a sharp version of Theorem~\ref{t:LT} with only one orbital $u$ (valid for all $p>0$). We allow $u$ to have an arbitrary norm. It is obvious from \eqref{eq:affine_volume_relate} that $\mathcal E_s^{\mathrm{aff}}(n_1, u)=n_1 \,\mathcal E_s^{\mathrm{aff}}(1, u)$, since $\Pi^{\ast,s}_2(n_1,u)=n_1^{-\frac{1}{2s}}\Pi_2^{\ast,s} u$ for a single orbital. We set $\mathcal E_s^{\mathrm{aff}}(u)=\mathcal E_s^{\mathrm{aff}}(1, u)$. Also, the particle density function reduces to $\rho=n_1 |u|^2$; any weight $n_1$ will cancel throughout the inequality, so we do not state our result with it.
\begin{thm}
\label{t:one}
    Consider $0<s<1$, $p>0$, $\alpha=p+\frac{n}{2s}$, and $u\in H^s(\R^n)$. Then,
    \[
\mathcal E_s^{\mathrm{aff}}(u)\,
\|u\|_{L^2}^\frac{4sp}{n}
\;\ge
C_{opt}^{p,n,s}
\|u\|_{L^{2\alpha^\prime}}^{2+\frac{4sp}{n}},
\]
and the constant is sharp, with equality if and only if there exists $\varphi\in \operatorname{SL}(n)$ such that $u\circ \varphi\in U_{p,n,s}$.
\end{thm}

First, we reduce to the case of a real-valued function. For $z,w\in \C$, the Cauchy-Schwarz inequality gives
\[
||z|-|w||^2\leq |z-w|^2.
\]
Thus, for $x\in \R^n,\theta\in\s^{n-1}$ and $t>0$
\[
\left||u(x+t\theta)|-|u(x)|\right|^2
\le
|u(x+t\theta)-u(x)|^2.
\]
By \eqref{eq:l2_fractional_projection}, we obtain the inequality
\begin{equation}
\label{eq:real_smaller}
\begin{split}
    \rho_{\Pi_2^{\ast,s} u}(\theta)^{-2s}&=\int_0^\infty r^{-2s-1}\int_{\R^n}|u(x+r\theta)-u(x)|^2dx \,dr
    \\
    &\geq  \int_0^\infty r^{-2s-1}\int_{\R^n}||u(x+r\theta)|-|u(x)||^2dx \,dr
    \\
    &= \rho_{\Pi_2^{\ast,s} |u|}(\theta)^{-2s}.
\end{split}
\end{equation}
This yields the set inclusion $\Pi_2^{\ast,s} u\subseteq \Pi_2^{\ast,s} |u|$, with equality if and only if there exists $\nu\in \R$ such that $u=e^{-i\nu}|u|$ almost everywhere. By \eqref{eq:affine_volume_relate} and \eqref{eq:real_smaller}, we see that the affine energy decreases when we replace $u$ by $|u|$:
\begin{equation}
\label{eq:real_reduce}
\begin{split}
 \mathcal E_s^{\mathrm{aff}}(u)&=n\omega_n^\frac{n+2s}{n}b_{n,s}\vol_n(\Pi^{\ast,s}_2u)^{-\frac{2s}{n}}
 \\
 &\geq n\omega_n^\frac{n+2s}{n}b_{n,s}\vol_n(\Pi^{\ast,s}_2|u|)^{-\frac{2s}{n}}
 \\
 &=\mathcal E_s^{\mathrm{aff}}(|u|),
\end{split}
\end{equation}
again with equality if and only if there exists $\nu\in \R$ such that $u=e^{-i\nu}|u|$ almost everywhere.

Next, recall that a non-negative, measurable function $f$ whose superlevel sets $\{f\geq t\}$ have finite volume for almost all $t>0$ satisfies the layer-cake formula
\[
f(x)=\int_0^\infty\chi_{\{f\geq t\}}(x)dt.
\]
For $\Omega\subset \R^n$ of finite volume, denote by $\Omega^\star$ the centered Euclidean ball with the same volume as $\Omega$. Then, the Schwarz symmetral of $f$, denoted $f^\star$, is
\[
f^\star(x)=\int_0^\infty\chi_{\{f\geq t\}^\star}(x)dt.
\]
J. Haddad and M. Ludwig established an affine fractional P\'olya-Szeg\"o inequality \cite[Theorem 14]{HL24}: for $f\in H^s(\R^n)$ nonnegative,
\begin{equation}
\label{eq:PS}
\vol_n(\Pi_{2}^{*, s} f)^{-\frac{2 s}{n}} \geq \vol_n(\Pi_{2}^{*, s} f^{\star})^{-\frac{2 s}{n}},
\end{equation}
with equality if and only if  $f$ is a translate of $f^{\star} \circ \phi$ for some $\phi \in \operatorname{SL}(n)$.

The rearranged function $f^\star$ is radial. Combining \eqref{eq:real_reduce}, \eqref{eq:PS}, and Proposition~\ref{p:affine_inequality}, we see that
\[
\mathcal E_s^{\mathrm{aff}}(u) \geq \mathcal E_s^{\mathrm{aff}}(|u|) \geq \mathcal E_s^{\mathrm{aff}}(|u|^\star) = \langle |u|^\star,(-\Delta)^s|u|^\star\rangle.
\]
We conclude with \eqref{eq:fracGN}. The equality conditions follow from the sharp equality conditions of each inequality used.

\section{The Fractional Case and Anisotropy}
\label{sec:main}
In this section, we prove Theorem~\ref{t:LT} using the $L^q$ Blaschke-Santal\'o inequality \eqref{eq:PBS} and the polar centroid bodies defined in \eqref{eq:polar_centroid}. We denote by $\mathcal{S}^e_{\omega_n}$ the class of origin-symmetric star bodies in $\R^n$ which have volume $\omega_n$. We fix $K\in \mathcal{S}^e_{\omega_n}$, set $q=2s$ and view $\Gamma_K^s:=\rho_{\Gamma^\circ_{2s} K}^{-2s}$ as an operator acting on $L^2(\R^n)$ via the quadratic form
\begin{equation}
\label{eq:gamma_def_1}
\langle u,\Gamma_K^su\rangle
=
\int_{\R^n}
\rho_{\Gamma^\circ_{2s} K}(\xi)^{-2s}|\widehat u(\xi)|^2\,d\xi.
\end{equation}
Since $K$ is a star body, it contains a centered Euclidean ball and is contained in one; as $\Gamma_{2s}^\circ \B=\B$, there exist constants $c_K,C_K>0$ such that $c_K|\xi|\leq \rho_{\Gamma_{2s}^\circ K}(\xi)^{-1}\leq C_K|\xi|$ for all $\xi\in\R^n$. Since $\Gamma_{\B}^s=(-\Delta)^s$, it follows that $\Gamma_K^s$ is a nonnegative self-adjoint (hence admissible, in the sense of Section~\ref{sec:fractional}) operator on $L^2(\R^n)$ whose norm $(\|\cdot\|_{L^2}^2 + \langle \cdot, \Gamma_K^s\cdot\rangle)^\frac{1}{2}$ is equivalent to the Sobolev norm on $H^s(\R^n)$; in particular, $\mathcal{D}(\Gamma_K^s)=H^s(\R^n)$.

Inserting the definition \eqref{eq:polar_centroid} into \eqref{eq:gamma_def_1} and using Fubini's theorem,
\begin{equation}
\label{eq:gamma_def_2}
\langle u,\Gamma_K^su\rangle
=
\frac{n+2s}{n\,m_{n,2s}\,\omega_n}
\int_K
\int_{\mathbb R^n}
|\langle z,\xi\rangle|^{2s}
|\widehat u(\xi)|^2\,d\xi\,dz.
\end{equation}
By Proposition~\ref{p:plancherel} and \eqref{eq:b_def}, we then have
\begin{equation}
\label{eq:gamma_def_3}
\langle u,\Gamma_K^su\rangle
=
b_{n,s}(n+2s)
\int_K
\int_0^\infty  t^{-1-2s} 
\int_{\R^n} 
|u(x+tz)-u(x)|^2\,dx\,dt\,dz.
\end{equation}
By \eqref{eq:l2_fractional_projection}, this is also
\begin{equation}
\label{eq:gamma_def_4}
\langle u,\Gamma_K^su\rangle
=
b_{n,s}(n+2s)
\int_K\rho_{\Pi_2^{\ast,s} u}(z)^{-2s}\,dz.
\end{equation}
By \eqref{eq:gamma_def_4}, polar coordinates \eqref{eq:og_polar_coordinates}, and the fact that radial functions of star-shaped sets are $(-1)$-homogeneous, we deduce
\begin{equation}
    \label{eq:gamma_def_5}
    \langle u,\Gamma_K^su\rangle=n\omega_nb_{n,s}\int_{\s^{n-1}}\rho_{\Pi^{\ast,s}_2u}(\theta)^{-2s}\rho_K(\theta)^{n+2s}d\sigma_n(\theta).
\end{equation}

We have the following relation between the fractional affine energy and the trace of $\Gamma_K^s$.
\begin{lem}
\label{l:affine_trace_indentity}
    Let $0<s<1$. Then, for every finite-rank system $(\boldsymbol{n},\boldsymbol{u})$,
    \begin{equation*}
\mathcal E_s^{\mathrm{aff}}(\boldsymbol n,\boldsymbol u)
=
\min_{K\in \mathcal{S}^e_{\omega_n}}
\Tr(\Gamma_K^s\gamma).
\end{equation*}
\end{lem}
\begin{proof}
Let $N$ be the (finite) rank of our system. By \eqref{eq:gamma_def_5} and Fubini's theorem,
\begin{align*}
\Tr(\Gamma_K^s\gamma)&=\sum_{j=1}^Nn_j\langle u_j,\Gamma_K^s u_j\rangle
\\
&=n\omega_nb_{n,s}\sum_{j=1}^Nn_j\int_{\s^{n-1}}\rho_{\Pi^{\ast,s}_2u_j}(\theta)^{-2s}\rho_K(\theta)^{n+2s}d\sigma_n(\theta)
\\
&=
n\omega_nb_{n,s}\int_{\s^{n-1}}\rho_{\Pi^{\ast,s}_2(\boldsymbol  n,\boldsymbol u)}(\theta)^{-2s}\rho_K(\theta)^{n+2s}d\sigma_n(\theta),
\end{align*}
where we inserted the radial function of $\Pi^{\ast,s}_2(\boldsymbol  n,\boldsymbol u)$ using the relationship \eqref{eq:fractional_body_system}. By (reverse) H\"older's inequality, with exponents $\frac{n}{n+2s}$ and $-\frac{n}{2s}$,
\begin{align*}
&\int_{\s^{n-1}}\rho_{\Pi^{\ast,s}_2(\boldsymbol  n,\boldsymbol u)}(\theta)^{-2s}\rho_K(\theta)^{n+2s}d\sigma_n(\theta) 
\\
&\geq \left(\int_{\s^{n-1}}\rho_K(\theta)^nd\sigma_n(\theta)\right)^\frac{n+2s}{n} \cdot \left(\int_{\s^{n-1}}\rho_{\Pi^{\ast,s}_2(\boldsymbol  n,\boldsymbol u)}(\theta)^nd\sigma_n(\theta)\right)^{-\frac{2s}{n}}.
\end{align*}
This particular application of the reverse H\"older's inequality is sometimes known as the dual Minkowski's first inequality. Under our constraint that $\vol_n(K)=\omega_n$, the integral involving $\rho_K^n$ is $1$ by \eqref{eq:polar_coordinates}. Consequently, by \eqref{eq:affine_energy_integral_relation}
\begin{align*}
\Tr(\Gamma_K^s\gamma)&\geq n\omega_nb_{n,s}\left(\int_{\s^{n-1}}\rho_{\Pi^{\ast,s}_2(\boldsymbol  n,\boldsymbol u)}(\theta)^nd\sigma_n(\theta)\right)^{-\frac{2s}{n}}
=\mathcal E_s^{\mathrm{aff}}(\boldsymbol n,\boldsymbol u).
\end{align*}
For a finite-rank system, $\rho_s$ is continuous and strictly positive on $\s^{n-1}$; hence $\Pi_2^{*,s}(\boldsymbol n,\boldsymbol u)$ is an origin-symmetric star body. Therefore, equality is obtained if and only if 
\begin{equation}
\label{eq:finite_rank_equality}
K
=
\left(
\frac{\omega_n}
{\operatorname{vol}_n\bigl(\Pi_2^{*,s}(\boldsymbol n,\boldsymbol u)\bigr)}
\right)^\frac{1}{n}
\Pi_2^{*,s}(\boldsymbol n,\boldsymbol u).
\end{equation}
This establishes the claimed identity.
\end{proof}

We first establish the anisotropic fractional Lieb-Thirring inequality in the case $p=1$.
\begin{thm}
\label{t:aniso}
    Let $0<s<1$, $\boldsymbol u=\{u_j\}_j\subset H^s(\R^n)$ be orthonormal in $L^2(\R^n)$, and let $\boldsymbol n=(n_j)_j\subset (0,1]$. Let $K\in \mathcal{S}^e_{\omega_n}$. Then,
\begin{equation}
\label{eq:affine_trace_inequality}
\Tr(\Gamma_K^s\gamma)\,
\|\boldsymbol n\|_{\ell^\infty}^\frac{2s}{n}
\geq
\frac{n}{n+4s}\,K_{1,n,s}^{\mathrm{cl}}
\int_{\mathbb R^n}\rho^{1+\frac{2s}{n}},
\end{equation}
where
\[
K_{1,n,s}^{\mathrm{cl}}=\frac{n}{n+2s}(2\pi)^{2s}\omega_n^{-\frac{2s}{n}}.
\]
\end{thm}

\begin{proof}
We need to collect some additional properties about $\Gamma_K^s$. For $E>0$, we define the Fourier projection operator $P_E$
\[
\widehat{P_E u}=\chi_{\{\rho_{\Gamma^\circ_{2s} K}^{-2s}\leq E\}}\hat u.
\]
For ease, set
\begin{equation}
\label{eq:Omega_set}
\Omega_E=\{\rho_{\Gamma^\circ_{2s} K}^{-2s}\leq E\}=E^\frac{1}{2s}\Gamma^\circ_{2s} K.
\end{equation}
By Fourier inversion, we have
\[
P_Eu
=
\frac1{(2\pi)^{n/2}}
\int_{\Omega_E}
e^{i\langle \cdot,\xi\rangle}\widehat u(\xi)\,d\xi.
\]
For a fixed $x$, define the function
\[
g_x=\frac{1}{(2\pi)^\frac{n}{2}}e^{-i\langle x,\cdot \rangle}\chi_{\Omega_E},
\]
in which case, $P_E u(x)=\langle g_x,\hat u \rangle$.

Similarly, we define $I-P_E$ by
\[
\widehat{(I-P_E)u}
=
\chi_{\{\rho_{\Gamma^\circ_{2s} K}^{-2s}>E\}}\widehat u.
\]
By the layer-cake formula and Fubini's theorem,
\begin{align*}
\int_{\R^n}
\rho_{\Gamma^\circ_{2s} K}^{-2s}(\xi)|\widehat u(\xi)|^2\,d\xi
&=
\int_{\R^n}
\int_0^\infty
\chi_{\{\rho_{\Gamma^\circ_{2s} K}^{-2s}>E\}}
|\widehat u(\xi)|^2\,dE\,d\xi\\
&=
\int_0^\infty
\int_{\R^n}
\chi_{\{\rho_{\Gamma^\circ_{2s} K}^{-2s}>E\}}
|\widehat u(\xi)|^2\,d\xi\,dE.
\end{align*}
Since $$\chi_{\{\rho_{\Gamma^\circ_{2s} K}^{-2s}>E\}}|\widehat u|^2=\left|\chi_{\{\rho_{\Gamma^\circ_{2s} K}^{-2s}>E\}}\widehat u\right|^2= \left|\widehat{(I-P_E)u}\right|^2,$$ Plancherel's identity \eqref{eq:plancherel} yields
\[
\int_{\R^n}
\chi_{\{\rho_{\Gamma^\circ_{2s} K}^{-2s}>E\}}
|\widehat u(\xi)|^2\,d\xi=\int_{\R^n}
\left|\widehat{(I-P_E)u}(\xi)\right|^2\,d\xi=
\int_{\R^n}
|(I-P_E)u(x)|^2\,dx.
\]
Each identity together culminates in
\begin{equation}
\label{eq:complicated_layer_cake}
\int_{\R^n}
\rho_{\Gamma^\circ_{2s} K}^{-2s}(\xi)|\widehat u(\xi)|^2\,d\xi=\int_0^\infty\|(I-P_E)u\|_{L^2}^2dE
\end{equation}

We return to our system. It suffices to consider $N$ functions $u_1,\dots,u_N \in H^s(\R^n)$ orthonormal in $L^2(\R^n)$ and weights $0< n_1,\dots,n_N \leq 1$. Then, the particle density function and matrix are
\[
\rho=\sum_{j=1}^Nn_j|u_j|^2, \quad \gamma=\sum_{j=1}^Nn_j|u_j\rangle \langle u_j|.
\]
We adapt the spectral cutoff argument of Frank, Hundertmark, Jex and Nam from \cite{FHJN21} to the affine geometric setting using the $L^q$ Blaschke-Santal\'o inequality and the operator $\Gamma_K^s$. We define the truncated and tail density functions
\[
\rho_{\leq E}
=
\sum_{j=1}^Nn_j|P_Eu_j|^2,
\qquad
\rho_{>E}(x)
=
\sum_{j=1}^Nn_j|(I-P_E)u_j|^2.
\]
Also, observe that, by \eqref{eq:gamma_def_1},
\begin{align*}
\Tr(\Gamma_K^s\gamma)
&=
\sum_{j=1}^Nn_j
\int_{\R^n}
\rho_{\Gamma^\circ_{2s} K}^{-2s}(\xi)|\widehat u_j(\xi)|^2\,d\xi\\
&=
\sum_{j=1}^Nn_j
\int_0^\infty
\int_{\R^n}
|(I-P_E)u_j(x)|^2\,dx\,dE\\
&=
\int_0^\infty
\int_{\R^n}
\sum_{j=1}^Nn_j|(I-P_E)u_j(x)|^2
\,dx\,dE.
\end{align*}
Thus, summing \eqref{eq:complicated_layer_cake} yields
\begin{equation}
\label{eq:trace_layer}
\Tr(\Gamma_K^s\gamma)=\int_0^\infty\int_{\R^n}\rho_{>E}(x)\,dx\,dE.
\end{equation}

We now bound the tail density function. To this end, the triangle inequality in $\C^N$ reveals
\begin{equation}
\label{eq:rho_relates}
\rho^\frac{1}{2} \leq \rho_{\leq E}^\frac{1}{2} + \rho_{>E}^\frac{1}{2}
\end{equation}
pointwise. The truncated function satisfies
\[
\rho_{\leq E} \leq \|\boldsymbol{n}\|_{\ell^\infty}\sum_{j=1}^N|P_E u_j|^2 =  \|\boldsymbol{n}\|_{\ell^\infty}\sum_{j=1}^N|\langle g_x,\widehat u_j\rangle|^2.
\]
Since the $u_j$ are orthonormal, so too are the $\hat{u_j}$, i.e., $\langle \hat u_j,\hat u_k \rangle=\langle u_j, u_k \rangle=\delta_{jk}$. Consequently, by Bessel's inequality,
\[
\sum_{j=1}^N|\langle g_x,\widehat u_j\rangle|^2
\leq \|g_x\|_{L^2}^2=
\frac1{(2\pi)^n}
\int_{\Omega_E}|e^{-i\langle x,\xi\rangle}|^2\,d\xi=
\frac{\operatorname{vol}_n(\Omega_E)}{(2\pi)^n}.
\]
But, by \eqref{eq:PBS} and \eqref{eq:Omega_set},
\[
\vol_n(\Omega_E) = E^\frac{n}{2s} \vol_n(\Gamma_{2s}^\circ K)\leq E^\frac{n}{2s}\omega_n.
\]
Combining these three estimates, we have the bound
\[
\rho_{\leq E} \leq E^\frac{n}{2s}\|\boldsymbol{n}\|_{\ell^\infty}\frac{\omega_n}{(2\pi)^n}
\]
This bound and \eqref{eq:rho_relates} create the tail bound
\[
\rho_{> E} \geq \left(\rho^\frac{1}{2}-E^\frac{n}{4s}\left(\|\boldsymbol{n}\|_{\ell^\infty}\frac{\omega_n}{(2\pi)^n}\right)^\frac{1}{2}\right)_+^2.
\]
Inserting this tail bound into \eqref{eq:trace_layer},
\[
\Tr(\Gamma_K^s\gamma)
\geq
\int_{\R^n}\int_0^\infty
\left(
\rho(x)^\frac{1}{2}
-
E^\frac{n}{4s}\left(\|\boldsymbol{n}\|_{\ell^\infty}\frac{\omega_n}{(2\pi)^n}\right)^\frac{1}{2}
\right)_+^2\,dE\,dx.
\]
Since
\[
\int_0^1(1-t^\frac{n}{4s})^2\,dt=\frac{n^2}{(n+2s)(n+4s)},
\]
a change of variables proves the claim, and we conclude the proof.
\end{proof}

If we let $\gamma$ be the density matrix associated with a system $(\boldsymbol{n},\boldsymbol{u})$, and let $\gamma_A$ be the density matrix associated with the system $(\boldsymbol{n},\boldsymbol{u}\circ A)$, where $\boldsymbol{u}\circ A=\{u\circ A:u\in \boldsymbol{u}\}$ and $A\in \operatorname{SL}(n)$, then \eqref{eq:simple} becomes
\[
\mathcal{E}_1^{\operatorname{aff}}(\boldsymbol{n},\boldsymbol{u})=\inf_{A\in \operatorname{SL}(n)}\Tr((-\Delta)\gamma_A).
\]
We take a moment to show that an analogue of this result is not true in the fractional case; in some sense, this identity corresponds to ellipsoids.
\begin{prop}
    Let $\boldsymbol u=\{u_j\}_j\subset H^s(\R^n)$ be orthonormal in $L^2(\R^n)$, and let $\boldsymbol n=(n_j)_j\subset (0,1]$. Let $0<s<1$. Then,
    \[
\mathcal E_s^{\mathrm{aff}}(\boldsymbol n,\boldsymbol u)
\leq
\inf_{A\in\mathrm{SL}(n)}
\Tr\bigl((-\Delta)^s\gamma_A\bigr),
    \]
    and the inequality is strict in general.
\end{prop}
\begin{proof}
We may assume that we have a system of finite rank $N$; the general case follows by monotonicity. By Lemma~\ref{l:affine_trace_indentity}, we have the relation
    \[
\mathcal E_s^{\mathrm{aff}}(\boldsymbol n,\boldsymbol u)
\leq
\inf_{K=A\B,\, A\in \operatorname{SL}(n)}
\Tr(\Gamma_K^s\gamma).
\]
Thus, it suffices to show that 
\begin{equation}
\label{eq:aniso_classic_relate}
\inf_{A\in\mathrm{SL}(n)}
\Tr\bigl((-\Delta)^s\gamma_A\bigr)
=\inf_{K=A\B,\, A\in \operatorname{SL}(n)}
\Tr(\Gamma_K^s\gamma).
\end{equation}
To see this, first let $K=A\B$, where $A\in\mathrm{SL}(n)$, in \eqref{eq:polar_centroid} and get
\begin{align*}
\rho_{\Gamma_{2s}^\circ A\B}(\xi)^{-2s}
&=
\frac{n+2s}{n\,m_{n,2s}\,\omega_n}
\int_{A\B}|\langle z,\xi\rangle|^{2s}\,dz\\
&=
\frac{n+2s}{n\,m_{n,2s}\,\omega_n}
\int_{\B}|\langle y,A^T\xi\rangle|^{2s}\,dy\\
&=|A^T\xi|^{2s},
\end{align*}
where we used $\Gamma_{2s}^\circ \B=\B$.

Moreover, notice that
\[
\widehat{(u_j\circ A)}(\xi)=\widehat u_j(A^{-T}\xi).
\]
Changing variables therefore gives
\begin{align*}
\operatorname{Tr}\bigl((-\Delta)^s\gamma_A\bigr)=\sum_jn_j\int_{\mathbb R^n}
|A^T\xi|^{2s}|\widehat u_j(\xi)|^2\,d\xi=\Tr\bigl(\Gamma_{A\B}^s\gamma\bigr).
\end{align*}
Taking the infimum over $A$ yields \eqref{eq:aniso_classic_relate}.

The infimum in \eqref{eq:aniso_classic_relate} will be attained. Indeed, if $\delta:=\min_{\theta\in\mathbb S^{n-1}}\rho_s(\theta)>0$, then, for every $A\in \operatorname{SL}(n)$, we have $\Tr\bigl((-\Delta)^s\gamma_A\bigr)
\geq \delta\|A\|_{\mathrm{op}}^{2s}.$ Thus, any minimizing sequence $\{A_k\}$ is bounded in the operator norm, and we may find a convergent subsequence. From the continuity of $A\mapsto \Tr\bigl((-\Delta)^s\gamma_A\bigr)$, we deduce the existence of $A_\star$ such that $\inf_{A\in\mathrm{SL}(n)}\Tr\bigl((-\Delta)^s\gamma_A\bigr)=\Tr\bigl((-\Delta)^s\gamma_{A_\star}\bigr)$.

With this in hand, we show that equality is not obtained in general. Note that
\[
\mathcal E_s^{\mathrm{aff}}(\boldsymbol n,\boldsymbol u)
=
\min_{A\in\mathrm{SL}(n)}
\operatorname{Tr}\bigl((-\Delta)^s\gamma_A\bigr)
\quad\Longleftrightarrow\quad
K\text{ from \eqref{eq:finite_rank_equality} is an ellipsoid}.
\]
It is easy to see that the body $K$ will not be an ellipsoid in general. 

For example, let $u(x)=\pi^{-\frac{n}{2}}\prod_{k=1}^n\frac{\sin x_k}{x_k}$, whose Fourier transform is $\widehat u(\xi)=2^{-\frac{n}{2}}\chi_{[-1,1]^n}(\xi)$ and, for $j=1,\ldots,N$, set $u_j(x)=u(x-\pi j e_1)$. The latter satisfy $\widehat u_j(\xi)=e^{-i\pi j\xi_1}\widehat u(\xi)$ and form an orthonormal system, since
\[
\langle u_i,u_j\rangle
=
2^{-n}\int_{[-1,1]^n}
e^{i\pi(i-j)\xi_1}\,d\xi
=
\delta_{ij}.
\]
These $u_j$ were chosen so that, by Proposition~\ref{p:plancherel}, each $\Pi^{\ast,s}_2u_j$ is a dilate of $\Gamma_{2s}^\circ[-1,1]^n$, which is not an ellipsoid. Then, by the definition \eqref{eq:fractional_proj_system}, the body $K$ from \eqref{eq:finite_rank_equality} is a dilate of $\Gamma_{2s}^\circ[-1,1]^n$, and again not an ellipsoid.
\end{proof}

We now lift Theorem~\ref{t:aniso} to all $p\geq 1$ via the Aizenman--Lieb moment-lifting argument \cite{AL78}. For $0<s<1$ and $p\geq 1$, recall the fractional semiclassical constant
\[
L_{p,n,s}^{\mathrm{cl}}
:=\frac{\omega_n}{(2\pi)^n}\frac{\Gamma(p+1)\Gamma\!\left(1+\frac{n}{2s}\right)}{\Gamma\!\left(p+\frac{n}{2s}+1\right)},
\]
and let $K_{p,n,s}^{\mathrm{cl}}$ denote its kinetic counterpart defined via \eqref{eq:constant_relate}, namely
\begin{equation}
\label{eq:cl_constant_relate}
K_{p,n,s}^{\mathrm{cl}}\,\bigl(L_{p,n,s}^{\mathrm{cl}}\bigr)^\frac{2s}{n}
=\frac{n}{n+2sp}\left(\frac{2sp}{n+2sp}\right)^\frac{2sp}{n}.
\end{equation}
Notice that for $p=1$ we have $L_{1,n,s}^{\mathrm{cl}}=\frac{\omega_n}{(2\pi)^n}\frac{2s}{n+2s}$, which recovers the expression for $K_{1,n,s}^{\mathrm{cl}}$ in Theorem~\ref{t:aniso}.

\begin{thm}
\label{t:aniso_lift}
    Let $0<s<1$, $p\geq 1$, and let $K\in \mathcal{S}^e_{\omega_n}$. Then, for every measurable $V:\R^n\to\R$ with $V_-\in L^{p+\frac{n}{2s}}(\R^n)$ and $V_+\in L^1_{\mathrm{loc}}(\R^n)$,
    \[
    \Tr\bigl(\Gamma_K^s+V\bigr)_-^p
    \leq
    \left(\frac{n+4s}{n}\right)^\frac{n}{2s} L_{p,n,s}^{\mathrm{cl}}
    \int_{\R^n} V_-(x)^{p+\frac{n}{2s}}\,dx.
    \]
\end{thm}
\begin{proof}
    First consider $p=1$. Applying Theorem~\ref{t:equivalence} in Appendix~\ref{sec:SK} (with $T=\Gamma_K^s$ and $\alpha=1+\frac{n}{2s}$) to Theorem~\ref{t:aniso} and using \eqref{eq:cl_constant_relate} gives the claimed inequality for $p=1$:
    \begin{equation}
    \label{eq:aniso_p1_spec}
    \Tr\bigl(\Gamma_K^s+V\bigr)_-
    \leq L_1 \int_{\R^n} V_-(x)^{1+\frac{n}{2s}}\,dx,
    \qquad
    L_1:=\left(\frac{n+4s}{n}\right)^\frac{n}{2s} L_{1,n,s}^{\mathrm{cl}}.
    \end{equation}

    Now let $p>1$ and write $\alpha=p+\frac{n}{2s}$. By the equivalence of (1) and (2) in Theorem~\ref{t:equivalence}, it suffices to consider a nonnegative function $W\in L^\alpha(\R^n)$ and prove the bound for $\Gamma_K^s-W$. For every $E>0$, observe that $$(W-E)_+^{1+\frac{n}{2s}}\leq E^{-(p-1)}W^{p+\frac{n}{2s}},$$ so $(W-E)_+\in L^{1+\frac{n}{2s}}(\R^n)$. Since $W\leq (W-E)_++E$, the $p=1$ case \eqref{eq:aniso_p1_spec} (together with the argument in the proof of Theorem~\ref{t:equivalence}) implies that $\Gamma_K^s-W$ is well-defined on $H^s(\R^n)$ and has discrete spectrum in $(-\infty,-E)$ for every $E>0$; thus its negative spectrum is discrete.

    Let $\{\lambda_j\}$ be the negative eigenvalues of $\Gamma_K^s-W$, counted with multiplicity. For every $j$,
    \[
    |\lambda_j|^p
    = p(p-1)\int_0^{|\lambda_j|} E^{p-2}(|\lambda_j|-E)\,dE
    = p(p-1)\int_0^\infty E^{p-2}(\lambda_j+E)_-\,dE.
    \]
    Summing over $j$ and applying Tonelli's theorem gives
    \begin{equation}
    \label{eq:layer_cake}
    \Tr\bigl(\Gamma_K^s-W\bigr)_-^p
    = p(p-1)\int_0^\infty E^{p-2}\Tr\bigl(\Gamma_K^s-W+E\bigr)_-\,dE.
    \end{equation}
    As quadratic forms, $\Gamma_K^s-W+E \geq \Gamma_K^s-(W-E)_+$, so \eqref{eq:aniso_p1_spec} yields
    \[
    \Tr\bigl(\Gamma_K^s-W+E\bigr)_-
    \leq \Tr\bigl(\Gamma_K^s-(W-E)_+\bigr)_-
    \leq L_1 \int_{\R^n} (W(x)-E)_+^{1+\frac{n}{2s}}\,dx.
    \]
    Substituting this estimate back into \eqref{eq:layer_cake}, applying Tonelli's theorem, and changing variables $E=tW(x)$, we obtain
    \begin{align*}
    \Tr\bigl(\Gamma_K^s-W\bigr)_-^p
    &\leq L_1\, p(p-1)\int_{\R^n}\int_0^{W(x)} E^{p-2}(W(x)-E)^{1+\frac{n}{2s}}\,dE\,dx
    \\
    &= L_1 \int_{\R^n} W(x)^\alpha\,dx \left(p(p-1)\int_0^1 t^{p-2}(1-t)^{1+\frac{n}{2s}}\,dt\right)
    \\
    &= L_1 \frac{\Gamma(p+1)\Gamma\!\left(2+\frac{n}{2s}\right)}{\Gamma\!\left(p+\frac{n}{2s}+1\right)}\int_{\R^n} W(x)^\alpha\,dx.
    \end{align*}
    Since $\Gamma\!\left(2+\frac{n}{2s}\right)=\frac{n+2s}{2s}\Gamma\!\left(1+\frac{n}{2s}\right)$ and $L_{1,n,s}^{\mathrm{cl}}=\frac{\omega_n}{(2\pi)^n}\frac{2s}{n+2s}$, we conclude that
    \[
    L_1 \frac{\Gamma(p+1)\Gamma\!\left(2+\frac{n}{2s}\right)}{\Gamma\!\left(p+\frac{n}{2s}+1\right)}
    = \left(\frac{n+4s}{n}\right)^\frac{n}{2s} L_{p,n,s}^{\mathrm{cl}},
    \]
    which completes the proof.
\end{proof}

We immediately deduce the following kinetic version for all $p\geq 1$.
\begin{cor}
\label{cor:kinetic_iso_LT}
    Let $0<s<1$, $p\geq 1$ and let $\alpha=p+\frac{n}{2s}$. Let $\boldsymbol u=\{u_j\}_j\subset H^s(\R^n)$ be orthonormal in $L^2(\R^n)$, and let $\boldsymbol n=(n_j)_j\subset (0,1]$. Let $K\in \mathcal{S}^e_{\omega_n}$. Then,
    \[
    \Tr\bigl(\Gamma_K^s\gamma\bigr)\, \|\boldsymbol n\|_{\ell^{p^\prime}}^\frac{2sp}{n} \geq 
    \frac{n}{n+4s}\,K_{p,n,s}^{\mathrm{cl}}\|\rho\|_{L^{\alpha^\prime}}^{1+\frac{2sp}{n}}.
    \]
\end{cor}
\begin{proof}
    The claim follows from Theorem~\ref{t:aniso_lift}, Theorem~\ref{t:equivalence} in Appendix~\ref{sec:SK}, and \eqref{eq:cl_constant_relate}.
\end{proof}

We can now prove the fractional affine $L^p$ Lieb-Thirring inequality for the affine energy advertised in the introduction.
\begin{proof}[Proof of Theorem~\ref{t:LT}]
    Recall that we need to merely establish the inequality with \textit{a constant} to establish the existence of a best constant. We will show that the inequality holds with the constant $\frac{n}{n+4s}K_{p,n,s}^{\mathrm{cl}}$. We may assume that our system has finite rank; the general case follows by monotonicity. In this case, the claim is entirely equivalent to Corollary~\ref{cor:kinetic_iso_LT}. Indeed, on one hand, if we know the claimed inequality, then using $\mathcal E_s^{\mathrm{aff}}(\boldsymbol n,\boldsymbol u) \leq \Tr\bigl(\Gamma_K^s\gamma\bigr)$ by Lemma~\ref{l:affine_trace_indentity} yields Corollary~\ref{cor:kinetic_iso_LT}. Conversely, if we know Corollary~\ref{cor:kinetic_iso_LT}, then taking the infimum over $K\in \mathcal{S}^e_{\omega_n}$, which is achieved by Lemma~\ref{l:affine_trace_indentity}, yields the inequality for $\mathcal E_s^{\mathrm{aff}}(\boldsymbol n,\boldsymbol u)$. We conclude.
\end{proof}

In particular, we have established $K_{p,n,s}^{\mathrm{aff}}\geq \frac{n}{n+4s}K_{p,n,s}^{\mathrm{cl}}$ for all $p\geq 1$. By Weyl's law for $(-\Delta)^s$ (see, e.g., \cite{FR18}), the classical optimal constant satisfies $L_{p,n,s}\geq L_{p,n,s}^{\mathrm{cl}}$, which via \eqref{eq:constant_relate} and \eqref{eq:cl_constant_relate} is equivalent to $K_{p,n,s}\leq K_{p,n,s}^{\mathrm{cl}}$. Combining this with $K_{p,n,s}^{\mathrm{aff}}\leq K_{p,n,s}$ from \eqref{eq:affine_trace_relate} yields
\[
\frac{n}{n+4s}\,K_{p,n,s}
\leq \frac{n}{n+4s}\,K_{p,n,s}^{\mathrm{cl}}
\leq K_{p,n,s}^{\mathrm{aff}}
\leq K_{p,n,s}
\leq K_{p,n,s}^{\mathrm{cl}},
\]
showing in particular that $\lim_{n\to\infty}\frac{K_{p,n,s}^{\mathrm{aff}}}{K_{p,n,s}}=\lim_{s\to 0^+}\frac{K_{p,n,s}^{\mathrm{aff}}}{K_{p,n,s}}=1$.

\section{Anisotropy for Small $p$}
\label{sec:small_p}
The Aizenman--Lieb lifting argument in Section~\ref{sec:main} starts at $p=1$ and therefore does not address the range $0\leq p<1$. In this section, we establish anisotropic Lieb-Thirring inequalities for $\Gamma_K^s$ (uniform in $K$) at the endpoint $p=0$ (so-called eigenvalue counting) and then lift to $0<p<1$. Our geometric input here is J. Haddad's and M. Ludwig's affine fractional $L^2$ Sobolev inequality from \eqref{eq:lp_fractional_affine_sobolev}. We collect the following recasting of their inequality; recall the notation $\mathcal{E}_s^{\operatorname{aff}}$ for a single orbital from Section~\ref{sec:single}. The value of the ratio of constants $\frac{b_{n,s}}{\sigma_{n,s}}$ can be found, in terms of gamma functions, in \eqref{eq:ratio_of_constant}.
\begin{cor}
\label{c:recasted}
    Let $0<s<1$ and $u\in H^s(\R^n)$.
    Then,
    \[
\mathcal E_s^{\mathrm{aff}}(u)
\ge
\frac{b_{n,s}}{\sigma_{n,s}}\|u\|_{L^\frac{2n}{n-2s}}^2.
\]
\end{cor}
\begin{proof}
    This is an immediate application of \eqref{eq:affine_volume_relate} and \eqref{eq:lp_fractional_affine_sobolev}.
\end{proof}

In \cite[Theorem 2.1]{FLS10}, R. Frank, E. Lieb and R. Seiringer established the following equivalence between Lieb-Thirring and Sobolev inequalities. Here, $N(A)$ is the ``zeroth moment trace'': $N(A)=\# \{\lambda:\lambda<0\}$, which counts with multiplicity the number of negative eigenvalues of a self-adjoint operator $A$.
\begin{prop}[The FLS Equivalence]
\label{p:equivalence_FLS}
Let $T$ be a non-negative, self-adjoint operator with form domain $\mathcal{D}(T)$. Suppose $T$ satisfies the following three conditions:
\begin{enumerate}
    \item If $u,v\in \mathcal{D}(T)$ are real valued, then $$\langle u+iv,T(u+iv)\rangle= \langle u,Tu\rangle + \langle v,Tv\rangle.$$
    \item If $u\in \mathcal{D}(T)$ is real valued, then $|u|\in \mathcal{D}(T)$ and $\langle |u|,T|u|\rangle \leq \langle u,Tu\rangle$.
    \item There is a measurable, almost everywhere positive function $w$ such that, if $u\in \mathcal{D}(T)$ is non-negative, then $v:=\min(u,w)\in \mathcal{D}(T)$ and $\langle v,Tv\rangle \leq \langle u,Tu\rangle$. Moreover, there exists a dense (with respect to the norm $(\|\cdot\|_{L^2}^2 + \langle \cdot, T\cdot\rangle)^\frac{1}{2}$) subset $Q$ of $\mathcal{D}(T)$ such that $w^{-1}Q$ is dense in $L^2(\R^n, w^\frac{2\kappa}{\kappa-1}dx)$ for some $1<\kappa <+\infty$.
\end{enumerate}
Then, the following are equivalent:
\begin{enumerate}
    \item $T$ satisfies the Sobolev inequality with some constant $0<S<\infty$: for all $u\in \mathcal{D}(T)$,
    \begin{equation}
    \label{eq:operator_Sobolev}
    \langle u,Tu\rangle \geq S\left(\int_{\R^n}|u|^\frac{2\kappa}{\kappa-1}dx \right)^\frac{\kappa-1}{\kappa};
    \end{equation}
    \item $T$ satisfies the Lieb-Thirring inequality with some constant $0<L<\infty$: for all non-negative $W\in L^\kappa(\R^n)$,
    \[
    N(T-W)\leq L \int_{\R^n} W^\kappa dx.
    \]
\end{enumerate}
Moreover, for a given constant $S$ in (1), the constant $L$ in (2) can be chosen in $[S^{-\kappa},e^{\kappa-1}S^{-\kappa}]$.
\end{prop}
We show that the operator $\Gamma_K^s$ satisfies a zeroth moment Lieb-Thirring inequality.
\begin{prop}
\label{p:counting_lieb}
    Let $0<s<1$ and let $K\in \mathcal{S}^e_{\omega_n}$. Then, for every non-negative $W\in L^\frac{n}{2s}(\R^n)$,
    \begin{equation}
    \label{eq:counting_lieb}
    N(\Gamma_K^s-W) \leq e^{\frac{n-2s}{2s}}\left(\frac{\sigma_{n,s}}{b_{n,s}}\right)^\frac{n}{2s}\int_{\R^n}W(x)^\frac{n}{2s}dx.
    \end{equation}
\end{prop}
\begin{proof}
    By Corollary~\ref{c:recasted} and Lemma~\ref{l:affine_trace_indentity}, for every $u\in H^s(\R^n)$
    \begin{align*}
        \langle u,\Gamma_K^s u \rangle \geq \mathcal E_s^{\mathrm{aff}}(u) \geq \frac{b_{n,s}}{\sigma_{n,s}}\|u\|_{L^\frac{2n}{n-2s}}^2.
    \end{align*}
    Thus, $\Gamma_K^s$ satisfies a Sobolev inequality of the form \eqref{eq:operator_Sobolev} with form domain $\mathcal{D}(\Gamma_K^s)=H^s(\R^n)$, $\kappa=\frac{n}{2s}$ and $S=\frac{b_{n,s}}{\sigma_{n,s}}$. We now verify that $\Gamma_K^s$ satisfies the three conditions in Proposition~\ref{p:equivalence_FLS}.

    Let $u,v\in H^s(\R^n)$ be real valued. Notice that, for every $x,z\in \R^n$ and $r>0$,
    \begin{align*}
    &|(u+iv)(x+rz)-(u+iv)(x)|^2
    \\
    &=|(u(x+rz)-u(x))+i(v(x+rz)-v(x))|^2
    \\
    &=|u(x+rz)-u(x)|^2+|v(x+rz)-v(x)|^2
    \end{align*}
    Thus, by \eqref{eq:gamma_def_3},
    \[
    \langle (u+iv), \Gamma_K^s(u+iv)\rangle =  \langle u, \Gamma_K^su\rangle +  \langle v, \Gamma_K^sv\rangle,
    \]
    which is the first condition. The second condition is \eqref{eq:real_smaller} and \eqref{eq:gamma_def_4}. For the third condition, simply take $w=1$ and $Q=C_c^\infty(\R^n)$. The fact that, for nonnegative $u\in \mathcal{D}(\Gamma_K^s)$ and $v=\min(u,1)$, $\langle v,\Gamma_K^s v\rangle \leq \langle u,\Gamma_K^s u\rangle$ follows from, for $a,b\geq 0$,
    \[
|\min(a,1)-\min(b,1)|\le |a-b|
\]
and \eqref{eq:gamma_def_3}. Since the norm $(\|\cdot\|_{L^2}^2 + \langle \cdot, \Gamma_K^s\cdot\rangle)^\frac{1}{2}$ is equivalent to the Sobolev norm on $H^s(\R^n)$, $Q=C_c^\infty(\R^n)$ is dense in $\mathcal{D}(\Gamma_K^s)$ and in $L^2(\R^n)$.

    Consequently, by Proposition~\ref{p:equivalence_FLS}, we have the claimed inequality \eqref{eq:counting_lieb}.
\end{proof}

The ``counting'' Lieb-Thirring inequality is, in some sense, the strongest, as a clever layer-cake argument implies the Lieb-Thirring inequalities for all $p>0$. We now apply this standard technique to our setting and deduce an anisotropic Lieb-Thirring inequality for $\Gamma_K^s$ when $0<p<1$ (the same proof yields an estimate for all $p>0$, though Theorem~\ref{t:aniso_lift} provides a sharper constant when $p\geq 1$). We write $N(E,A)=\#\{\lambda:\lambda<E\}$ for the number of eigenvalues of a self-adjoint operator $A$ less than $E\in \R$ counted with multiplicity; then $N(A)=N(0,A)$.
\begin{thm}
\label{t:ansito_LT}
    Let $0<s<1$ and $p>0$. Let $K\in \mathcal{S}^e_{\omega_n}$. Then, for every measurable $V:\R^n\to\R$ with $V_-\in L^{p+\frac{n}{2s}}(\R^n)$ and $V_+\in L^1_{\mathrm{loc}}(\R^n)$,
    \[
    \Tr\bigl(\Gamma_K^s+V\bigr)^p_-
    \leq
    \tilde L_{p,n,s}^{\operatorname{aff}}\int_{\R^n}V_-(x)^{p+\frac{n}{2s}}\,dx,
    \]
    where
    $\tilde L_{p,n,s}^{\operatorname{aff}}=e^{\frac{n-2s}{2s}}\left(\frac{\sigma_{n,s}}{b_{n,s}}\right)^\frac{n}{2s}\frac{\Gamma(p+1)\Gamma(1+\frac{n}{2s})}{\Gamma(p+\frac{n}{2s}+1)}$.
\end{thm}
\begin{proof}
    Write $\alpha=p+\frac{n}{2s}$. By the equivalence of items (1) and (2) in Theorem~\ref{t:equivalence} in the Appendix, the claimed inequality is entirely equivalent to
    \begin{equation}
    \label{eq:aniso_nonnegative}
    \Tr\bigl(\Gamma_K^s-W\bigr)^p_-
    \leq
    \tilde L_{p,n,s}^{\operatorname{aff}}\int_{\R^n}W(x)^\alpha\,dx,
    \end{equation}
    where $W$ is any nonnegative function in $L^{\alpha}(\R^n)$ (note that Theorem~\ref{t:equivalence} writes $p\geq 1$, but the proof of the equivalence of its first two claims holds for all $p>0$). 
    
    We will show inequality \eqref{eq:aniso_nonnegative}. Let $L=e^{\frac{n-2s}{2s}}\left(\frac{\sigma_{n,s}}{b_{n,s}}\right)^\frac{n}{2s}$. Let $\lambda_j$ be the negative eigenvalues of $\Gamma_K^s-W$. Notice that 
    \[
|\lambda_j|^p=p\int_0^{|\lambda_j|}E^{p-1}\,dE=p\int_0^\infty E^{p-1}\chi_{\{E<|\lambda_j|\}}\,dE.
\]
Therefore,
\begin{align*}
\Tr(\Gamma_K^s-W)_-^p &= \sum_j|\lambda_j|^p=p\int_0^\infty E^{p-1}\sum_j\chi_{\{E<|\lambda_j|\}}\,dE
\\
&=p\int_0^\infty E^{p-1}N(-E,\Gamma_K^s-W)\,dE
\end{align*}
    It is easy to see that, for every $E>0$,  $$N(-E,\Gamma_K^s-W) = N(\Gamma_K^s-W +E) \leq N(\Gamma_K^s-(W-E)_+).$$ Then, by \eqref{eq:counting_lieb},
    \[
    N(-E,\Gamma_K^s-W) \leq L\int_{\R^n}(W(x)-E)_+^\frac{n}{2s}dx.
    \]
    Here, we used that $(W-E)_+^{\frac n{2s}}\le E^{-p}W^{p+\frac n{2s}}$ for $E>0$ implies $(W-E)_+\in L^\frac{n}{2s}(\R^n)$. Combining these three facts, we obtain the inequality
    \[
    \Tr(\Gamma_K^s-W)_-^p \leq Lp\int_0^\infty E^{p-1}\int_{\R^n}(W(x)-E)_+^\frac{n}{2s}dxdE.
    \]
    By Tonelli's theorem, we have
    \begin{align*}
    \Tr(\Gamma_K^s-W)_-^p &\leq Lp\int_{\R^n}\int_0^{W(x)} E^{p-1}(W(x)-E)^\frac{n}{2s}dEdx
    \\
    &= L\int_{\R^n}W(x)^\alpha dx \left(p\int_0^1t^{p-1}(1-t)^\frac{n}{2s}dt\right),
    \end{align*}
    where we used a variable substitution $E=tW(x)$. We conclude with an application of the Beta function.    
\end{proof}

Note that the constant in Theorem~\ref{t:ansito_LT} is strictly worse than that in Theorem~\ref{t:aniso_lift} for $p\geq 1$.

\appendix
\section{Equivalence Between Schr\"odinger \\ and Kinetic Formulations}
\label{sec:SK}
This section is dedicated to proving the following.
\begin{thm}
\label{t:equivalence}
    Let $T$ be an admissible operator on $L^2(\R^n)$. Fix $\alpha\in (0,\infty)$ and $1\leq p<\alpha$, and let $0<L<\infty$. Then, the following are equivalent.
    \begin{enumerate}
        \item for every measurable $V:\R^n\to\R$ with $V_+\in L^1_{\operatorname{loc}}(\R^n)$ and $V_-\in L^{\alpha}(\R^n)$, one has
\begin{equation}
\label{eq:SPLT_gen}
\Tr(T+V)_-^p\leq L \int_{\R^n}V_-(x)^\alpha dx;
\end{equation}
\item for every measurable $W:\R^n\to \R_+$ with $W\in L^\alpha(\R^n)$, if $T_W=T-W$, then
\begin{equation}
\label{eq:stronger_split}
\Tr(T_W)_-^p\leq L \int_{\R^n}W(x)^\alpha dx;
\end{equation}
\item for every $\boldsymbol{n}=(n_j)_j\subset (0,1]$ with $\|\boldsymbol n\|_{\ell^{p^\prime}}<\infty$ and every $\boldsymbol{u}=\{u_j\}_j\subset \mathcal{D}(T)$ orthonormal in $L^2(\R^n)$, if we define the density matrix $\gamma$ and density function $\rho$ by \eqref{eq:density_matrix} and \eqref{eq:density_function} as usual and
\[
\operatorname{Tr}(T\gamma)
=\sum_j n_j\|T^\frac{1}{2}u_j\|_{L^2}^2,
\]
then we have
\begin{equation}
\label{eq:kinetic_SPLT_gen}
\Tr\bigl(T\gamma\bigr)\, \|\boldsymbol n\|_{\ell^{p^\prime}}^\frac{p}{\alpha-p} \geq 
K\|\rho\|_{L^{\alpha^\prime}}^{\frac{\alpha}{\alpha-p}},
\end{equation}
where 
\begin{equation}
\label{eq:constant_relate_gen}
K 
=
\frac{\alpha-p}{\alpha}
\left(\frac{p}{\alpha L^\frac{1}{p}}\right)^\frac{p}{\alpha-p}.
\end{equation}
    \end{enumerate}
\end{thm}
Taking $T=(-\Delta)^s$ and $\alpha=p+\frac{n}{2s}$ in Theorem~\ref{t:equivalence} yields the equivalence between \eqref{eq:SPLT} and \eqref{eq:kinetic_SPLT}. Our proof is inspired by the proof of the equivalence of the two formulations of the $L^p$ Lieb-Thirring inequality from \cite{FGL21}. The functions $W$ appearing in \eqref{eq:stronger_split} are sometimes called \textit{attractive potentials}. 

The rest of this section is dedicated to the proof of Theorem~\ref{t:equivalence}.

\medskip
First we show the equivalence between (1) and (2). Observe that, as quadratic forms, $$T+V=T-V_-+V_+\geq T-V_-=T_{V_-}.$$ It follows that, for every $p\geq 1$,
\[
\Tr(T+V)_-^p
\leq
\Tr(T_{V_-})_-^p.
\]
In particular, \eqref{eq:SPLT_gen} follows from \eqref{eq:stronger_split}. On the other hand, \eqref{eq:stronger_split} follows from \eqref{eq:SPLT_gen} by taking $V=-W,$ so that $V_-=W$; therefore, the two formulations are equivalent, with the same constant.

We now show the equivalence between (2) and (3).

First, we assume \eqref{eq:stronger_split} and prove \eqref{eq:kinetic_SPLT_gen}. We may assume that the system has finite rank $N$, and then take the limit in $N$ using monotone convergence. The attractive potential $W\in L^\alpha(\R^n)$ serves as a dummy variable, to be chosen later. For now, assume that $W$ is bounded and compactly supported. By \eqref{eq:stronger_split}, $(T_W)_-$ is compact, and, therefore, $T_W$ has a discrete negative spectrum. We denote by $\lambda_k$ the negative eigenvalues of $T_W$, thus, $\Tr(T_W)_-^p = \sum_k|\lambda_k|^p$.

Notice that, for a function $u\in \mathcal{D}(T)$, 
\begin{equation}
\label{eq:H_W_action}
    \langle u,T_W u \rangle = \langle u, T u \rangle - \langle u,Wu \rangle.
\end{equation}
 Then, summing \eqref{eq:H_W_action} yields
\begin{align*}
\sum_{j=1}^Nn_j  \langle u_j,T_W u_j \rangle &= \sum_{j=1}^Nn_j\langle u_j, T u_j \rangle - \int_{\R^n}W(x)\sum_{j=1}^N n_j|u_j(x)|^2dx
\\
&=\Tr(T\gamma) - \int_{\R^n}W(x)\rho(x)dx.
\end{align*}
Define the sequence $(b_j)_j$ by $b_j=\langle u_j,(T_W)_-u_j\rangle$. Then, 
\begin{equation}
\label{eq:bounded_difference}
\begin{split}
    \int_{\R^n}W(x)\rho(x)dx-\Tr(T\gamma) &= \sum_{j=1}^Nn_j  \langle u_j,(-T_W) u_j \rangle 
    \\
    &\leq \sum_{j=1}^Nn_j  \langle u_j,(T_W)_- u_j \rangle
    \\
    &=\sum_{j=1}^Nn_jb_j
    \\
    &\leq \|\boldsymbol n\|_{\ell^{p^{\prime}}}\|b\|_{\ell^p},
\end{split}
\end{equation}
where we used H\"older's inequality for sequences.

We claim that, for every $p\geq 1,$ 
\begin{equation}
\label{eq:bTR}
\|b\|_{\ell^p}^p \leq \Tr(T_W)_-^p.
\end{equation}
Indeed, let $\{\psi_k\}$ form an orthonormal eigenbasis of the negative spectral subspace of $T_W$. The negative eigenvalues $\lambda_k$ are counted with multiplicity, so that $\psi_k$ is associated with $\lambda_k$:
\[
(-T_W)\psi_k=|\lambda_k|\psi_k \implies (T_W)_-\psi_k=|\lambda_k|\psi_k
\]
For $u\in \mathcal{D}(T)$ with $\|u\|_{L^2}=1$, we have the decomposition
\[
u=u_0+\sum_kc_k\psi_k, \quad u_0\in \operatorname{Ker}((T_W)_-), \, c_k=\langle \psi_k,u \rangle.
\]
By orthogonality, we observe that
\begin{equation}
\label{eq:to_use_jensen}
\|u_0\|_{L^2}^2+\sum_{k}|c_k|^2=1.
\end{equation}
Notice that $(T_W)_-u=\sum_k c_k|\lambda_k|\psi_k$. Therefore, $\langle u,(T_W)_-u \rangle=\sum_k |c_k|^2|\lambda_k|$. We can define the operator $(T_W)_-^p$ by the spectral theorem, $(T_W)_-^p\psi_k=|\lambda_k|^p\psi_k$. In particular, $(T_W)_-^pu=\sum_k c_k|\lambda_k|^p\psi_k$. Consequently, by Jensen's inequality (with weights from \eqref{eq:to_use_jensen})
\[
\langle u,(T_W)_-u \rangle^p=\left(\sum_k |c_k|^2|\lambda_k|\right)^p \leq \sum_k |c_k|^2|\lambda_k|^p=\langle u,(T_W)_-^pu \rangle.
\]

We turn to our sequence of orthonormal functions $u_j$. Summing the above inequality yields
\begin{align*}
\|b\|_{\ell^p}^p&=\sum_{j=1}^N\langle u_j,(T_W)_-u_j \rangle^p
\\
&\leq \sum_{j=1}^N\langle u_j,(T_W)_-^pu_j\rangle 
\\
&= \sum_{j=1}^N\sum_k|\lambda_k|^p|\langle \psi_k,u_j\rangle|^2 
\\
&= \sum_k|\lambda_k|^p\sum_{j=1}^N|\langle \psi_k,u_j\rangle|^2 
\\
&\leq \sum_k|\lambda_k|^p\|\psi_k\|_{L^2}^2 
\\
&= \sum_k|\lambda_k|^p = \Tr(T_W)_-^p,
\end{align*}
as claimed.

Next, we use our hypothesis: utilizing \eqref{eq:bTR} and \eqref{eq:stronger_split} yields
\begin{equation}
\label{eq:stronger_split_use}
\|b\|_{\ell^p}^p\leq L \int_{\R^n}W(x)^\alpha dx.
\end{equation}
Combining \eqref{eq:stronger_split_use} and \eqref{eq:bounded_difference} produces the inequality
\begin{equation}
\label{eq:split_use}
 \int_{\R^n}W(x)\rho(x)dx- \|\boldsymbol n\|_{\ell^{p^{\prime}}} L^\frac{1}{p} \left(\int_{\R^n}W(x)^\alpha dx\right)^\frac{1}{p}\leq \Tr(T\gamma).
\end{equation}
For bounded, compactly supported $W\geq 0$ with $\|W\|_{L^\alpha}\leq 1$, \eqref{eq:split_use} gives
\[
\int_{\R^n}W(x)\rho(x)\,dx
\leq \Tr(T\gamma)+\|\boldsymbol n\|_{\ell^{p^\prime}}\,L^\frac{1}{p}.
\]
Taking the supremum over such $W$ and using $L^\alpha$-duality shows that $\rho\in L^{\alpha^\prime}(\R^n)$. By approximation, \eqref{eq:split_use} therefore holds for every nonnegative $W\in L^\alpha(\R^n)$.

The next step is to optimize the attractive potential $W$. We divide into two cases. 

The first is $p=1$, in which case \eqref{eq:split_use} becomes
\begin{equation}
\label{eq:p_1}
    \Tr(T\gamma) \geq \int_{\R^n}\left(W(x)\rho(x)-\|\boldsymbol n\|_{\ell^\infty}LW(x)^\alpha\right)dx
\end{equation}
We now optimize over $W$ under the integral. For a fixed $\rho\geq 0$, define the function $g(w)=w\rho-\|\boldsymbol n\|_{\ell^\infty}Lw^{\alpha}$. This function achieves a maximum at $w_\star=\left(\frac{\rho}{\|\boldsymbol n\|_{\ell^\infty}L\alpha}\right)^\frac{1}{\alpha-1}$. Observe that
\[
\|\boldsymbol n\|_{\ell^\infty}\,L\,w_\star^{\alpha}
=
\frac{1}{\alpha}\rho w_\star,
\]
and, since $\alpha^\prime=\frac{\alpha}{\alpha-1}$, the maximum of $g$ is
\[
\sup_{w\ge0}g(w)=g(w_\star)
=
\frac{\alpha-1}{\alpha}
\frac{\rho^{\alpha^\prime}}{\big(\alpha\|\boldsymbol n\|_{\ell^\infty}L\big)^{\frac{1}{\alpha-1}}}.
\]

Thus, by choosing our attractive potential to be
\[
W(x)=
\left(
\frac{\rho(x)}{\alpha\|\boldsymbol n\|_{\ell^\infty}L}
\right)^\frac{1}{\alpha-1},
\]
\eqref{eq:p_1} becomes
\begin{equation}
\label{eq:p_1_2}
    \Tr(T\gamma)\|\boldsymbol n\|_{\ell^\infty}^{\frac{1}{\alpha-1}} \geq \frac{\alpha-1}{\alpha}\left(\alpha L\right)^{-\frac{1}{\alpha-1}}\int_{\R^n}\rho(x)^{\alpha^\prime}dx,
\end{equation}
which is the claimed inequality, after using the relation \eqref{eq:constant_relate_gen}.

We now consider the case when $p>1$. Write $t=\|W\|_{L^\alpha}$. Then, by H\"older's inequality
\[
\int_{\R^n}W(x)\rho(x)dx \leq t\|\rho\|_{L^{\alpha^\prime}},
\]
and there is equality for $W_t=t\left(\frac{\rho}{\|\rho\|_{L^{\alpha^\prime}}}\right)^{\alpha^\prime-1}$. Using this choice of $W_t$ in \eqref{eq:split_use} yields
\begin{equation}
\label{eq:p_g_1}
 t\|\rho\|_{L^{\alpha^\prime}}- \|\boldsymbol n\|_{\ell^{p^{\prime}}} L^\frac{1}{p} t^\frac{\alpha}{p}\leq \Tr(T\gamma).
\end{equation}
Optimizing over $t$, we find the left-hand side is maximized when $$t=\left(\frac{p}{\alpha}\frac{\|\rho\|_{L^{\alpha^\prime}}}{L^\frac{1}{p}\|\boldsymbol n\|_{\ell^{p^{\prime}}}}\right)^\frac{p}{\alpha-p}.$$
Inserting this value of $t$ into \eqref{eq:p_g_1} and using the relation \eqref{eq:constant_relate_gen} produces \eqref{eq:kinetic_SPLT_gen}.

We now prove the converse direction.

First, the rank-one case of \eqref{eq:kinetic_SPLT_gen}, by homogeneity, gives
\[
\|u\|_{L^{2\alpha^\prime}}^2
\leq K^{-\frac{\alpha-p}{\alpha}}
\|T^\frac{1}{2}u\|_{L^2}^{\frac{2(\alpha-p)}{\alpha}}
\|u\|_{L^2}^{\frac{2p}{\alpha}},
\qquad u\in\mathcal{D}(T).
\]
Consequently, H\"older's and Young's inequalities imply that, for every nonnegative $W\in L^\alpha(\R^n)$ and every $\varepsilon>0$, there exists a constant $C_{\varepsilon,W}>0$ such that
\[
\int_{\R^n}W(x)|u(x)|^2\,dx
\leq \varepsilon\|T^\frac{1}{2}u\|_{L^2}^2
+C_{\varepsilon,W}\|u\|_{L^2}^2.
\]
In particular, $T_W=T-W$ is well-defined on $\mathcal{D}(T)$.

We again work with a finite-rank system. By homogeneity, we may suppose that the sequence $(n_j)_j$ satisfies $\|\boldsymbol n\|_{\ell^{p^\prime}}=1$. Thus, we know that $$\Tr\bigl(T\gamma\bigr)\,  \geq K\|\rho\|_{L^{\alpha^\prime}}^{\frac{\alpha}{\alpha-p}},$$ and want to show \eqref{eq:stronger_split}. The function $\rho$, in particular the functions $u_j$ and the weights $n_j$, are the free variables. 

Fix a nonnegative, attractive potential $W\in L^{\alpha}(\R^n)$. Write $t=\|\rho\|_{L^{\alpha^\prime}}$. By H\"older's inequality,
\[
\int_{\R^n}W(x)\rho(x)dx-\Tr\bigl(T\gamma\bigr) \leq \|W\|_{L^\alpha}t - Kt^{\frac{\alpha}{\alpha-p}}.
\]
This time, we maximize the right-hand side in $t$ and find that the maximizing $t$ is 
\[
t=\left(\frac{\alpha-p}{\alpha}\frac{\|W\|_{L^\alpha}}{K}\right)^\frac{\alpha-p}{p}.
\]
Inserting this maximum yields the inequality
\begin{equation}
\label{eq:almost_converse}
\int_{\R^n}W(x)\rho(x)dx-\Tr\bigl(T\gamma\bigr) \leq\! \left(\frac{p}{\alpha}\right)\left(\frac{1}{K}\frac{\alpha-p}{\alpha}\right)^\frac{\alpha-p}{p} \!\!\|W\|_{L^\alpha}^{\frac{\alpha}{p}}.
\end{equation}
We first show that the negative spectrum of $T_W$ is discrete. Fix $\varepsilon>0$. If the spectral subspace corresponding to $(-\infty,-\varepsilon)$ were infinite-dimensional, we could choose $N$ orthonormal functions $u_j$ in this subspace and set $n_j=N^{-\frac{1}{p^\prime}}$, with $n_j=1$ when $p=1$. These functions belong to $\mathcal{D}(T)$, and $\|\boldsymbol n\|_{\ell^{p^\prime}}=1$, whereas
\[
\int_{\R^n}W(x)\rho(x)\,dx-\Tr(T\gamma)
\geq \varepsilon\sum_{j=1}^N n_j
=\varepsilon\, N^\frac{1}{p}.
\]
This contradicts \eqref{eq:almost_converse} as $N\to\infty$. Thus, the negative spectrum is discrete, with possible accumulation only at zero. If there are no negative eigenvalues, then we are done. Assume otherwise.

We now pick a function $\rho$. Let $\lambda_k$ and $\psi_k$ be as in the forward part, and consider the $N$th partial sum $S_N:=\sum_{k=1}^N|\lambda_k|^p$. Choose $u_j=\psi_j$ and $n_j=\frac{|\lambda_j|^{p-1}}{S_N^{1/p^\prime}}$, which should be understood as $1$ when $p=1$. In either case, notice that $\|\boldsymbol n\|_{\ell^{p^\prime}}=1$. By our choice of $u_j$, we have
\[
\int W(x)\rho(x)dx-\Tr\left(T \gamma\right)
=
\sum_{j=1}^N n_j|\lambda_j|
=
S_N^\frac{1}{p}.
\]

Thus, we have by \eqref{eq:almost_converse}
\[
S_N \leq \left(\frac{p}{\alpha}\right)^p\left(\frac{1}{K}\frac{\alpha-p}{\alpha}\right)^{\alpha-p} \|W\|_{L^\alpha}^{\alpha}.
\]
If there are exactly $N$ negative eigenvalues of $T_W$, then $S_N=\Tr(T_W)_-^p$. If there are infinitely many, send $N\to \infty$ and note that $\lim_{N\to \infty} S_N=\Tr(T_W)_-^p$. In either case, we obtain \eqref{eq:stronger_split} after relating the constants via \eqref{eq:constant_relate_gen}.

\medskip

\noindent {\bf Acknowledgments.}
The author had the idea for this work after attending a lecture series on Lieb–Thirring inequalities by Rupert Frank at the Institut Henri Poincar\'e in Paris during March and April 2025. We thank Rupert Frank for the great lectures and for answering the questions we had. We thank Yaozhong Qiu for the conversations during this time.

\medskip

\noindent {\bf Funding.} 
D. Langharst was funded by the U.S. National Science Foundation's MSPRF fellowship via NSF grant DMS-2502744.

\medskip
\noindent\textbf{Use of AI.}
As mentioned, I began considering affine Lieb--Thirring inequalities over a year ago, with the idea of using fractional $L^2$ polar projection bodies to construct an affine counterpart of the fractional kinetic energy. My familiarity with the relevant analytical literature was initially limited, and I set the project aside. In November 2026, I received complimentary access to OpenAI's Researcher program and began using ChatGPT to work through the analytical background, identify relevant literature, and discuss possible proof strategies.

In particular, ChatGPT drew my attention to the fractional Gagliardo--Nirenberg inequality in \eqref{eq:fracGN} from \cite{FLS16}, which is used in Theorem~\ref{t:one}; directed me to the connection between Sobolev and Lieb--Thirring counting inequalities in \cite{FLS10} (to be precise, the existence of the equivalence for very general quadratic forms), which was used in Proposition~\ref{p:counting_lieb}; and suggested adapting the spectral cutoff argument from \cite{FHJN21} for use in the proof of Theorem~\ref{t:aniso}. The project and its affine-geometric approach originated with me, while this assistance played an important role in identifying the analytical tools available in the literature and developing the arguments presented here.

\end{document}